\documentclass[11pt]{article}
\usepackage[T1]{fontenc}
\usepackage[utf8]{inputenc}
\usepackage{lmodern}
\usepackage{amsmath,amssymb,amsthm,mathtools}
\usepackage[margin=2.4cm]{geometry}
\usepackage{booktabs}
\usepackage{parskip}           
\usepackage{enumerate}         
\usepackage[backref=page]{hyperref}
\hypersetup{colorlinks=true,linkcolor=blue,urlcolor=blue}

\hypersetup{hidelinks}

\newtheorem{theorem}{Theorem}[section]
\numberwithin{equation}{section}
\newtheorem{proposition}[theorem]{Proposition}
\newtheorem{lemma}[theorem]{Lemma}
\newtheorem{corollary}[theorem]{Corollary}
\newtheorem{introthm}{Theorem}            

\theoremstyle{definition}
\newtheorem{definition}[theorem]{Definition}
\newtheorem{remark}[theorem]{Remark}
\newtheorem{remarks}[theorem]{Remarks}
\newtheorem{example}[theorem]{Example}

\newcommand{\Id}{{\rm Id}}
\newcommand{\Aut}{{\rm Aut}}
\newcommand{\Fix}{{\rm Fix}}
\newcommand{\Soc}{{\rm Soc}}
\newcommand{\Ret}{{\rm Ret}}
\newcommand{\Comp}{\mathcal{C}}
\newcommand{\bZ}{\mathbb{Z}}
\newcommand{\Sym}[1]{{\rm Sym} (#1)}    
\newcommand{\dl}{\triangleleft} 
\newcommand{\ol}[1]{\overline{#1}}

\newcommand{\BLS}{\mathcal{BLS}}

\newcommand{\selabel}[1]{\label{se:#1}}
\newcommand{\seref}[1]{Section~\ref{se:#1}}
\def\thlabel#1{\label{th:#1}}
\def\thref#1{Theorem~\ref{th:#1}}
\newcommand{\lelabel}[1]{\label{le:#1}}
\newcommand{\leref}[1]{Lemma~\ref{le:#1}}
\newcommand{\prlabel}[1]{\label{pr:#1}}
\newcommand{\prref}[1]{Proposition~\ref{pr:#1}}
\newcommand{\colabel}[1]{\label{co:#1}}
\newcommand{\coref}[1]{Corollary~\ref{co:#1}}
\newcommand{\relabel}[1]{\label{re:#1}}
\newcommand{\reref}[1]{Remark~\ref{re:#1}}
\newcommand{\rerefs}[1]{Remarks~\ref{re:#1}}
\newcommand{\exlabel}[1]{\label{ex:#1}}
\newcommand{\exref}[1]{Example~\ref{ex:#1}}
\newcommand{\delabel}[1]{\label{de:#1}}
\newcommand{\deref}[1]{Definition~\ref{de:#1}}
\newcommand{\eqlabel}[1]{\label{eq:#1}}
\newcommand{\equref}[1]{(\ref{eq:#1})}

\title{When does a solution of the quantum Yang-Baxter equation arise from a bijective crossed homomorphism?}

\author{G. Militaru}
\date{}

\begin{document}
\maketitle

\begin{abstract}
By the well-known construction of Lu, Yan and Zhu, every bijective
crossed homomorphism of groups (non-abelian $1$-cocycle) or,
equivalently, every skew left brace gives rise to a solution of
the set-theoretic braid equation. We answer the natural converse
question: which solutions of the braid equation arise in this way?
We prove that a solution $(X, \, R)$ arises from a skew left brace
if and only if the set $X$ admits a group structure satisfying three
explicit conditions. We also give a categorical form of this criterion
and, for irretractable non-degenerate solutions, a simple
group-theoretic one. Apart from the flip map, no Lyubashenko solution arises from a skew left brace,
and we construct an infinite family of involutive non-degenerate
solutions which satisfy four natural necessary conditions, yet do
not arise in this way. Finally, we prove that every algebraic category,
in particular the category of skew left braces, admits a full embedding
into the category of idempotent solutions of the braid equation.
\end{abstract}

\medskip


\smallskip



\section*{Introduction}

The celebrated quantum Yang--Baxter equation has had a major impact on many areas of pure mathematics and mathematical physics: solvable models of statistical mechanics; conformal field theory; Hopf algebras and quantum
groups; invariants of knots and three-dimensional manifolds; braided monoidal categories; non-commutative algebraic geometry -- to name just a few  (see \cite{CMZ, K, lamrad} and the references therein). The classification of all invertible solutions on a given finite-dimensional vector space $V$ is central to the construction of integrable models in mathematical physics. Unfortunately, this problem is very difficult (see, e.g., \cite{hiet_2}).

For this reason, Drinfel'd \cite{dr} proposed the study of the Yang--Baxter (YB) equation at the level of sets: given a set $X$, find all maps $r \colon X \times X \to X \times X$ such that $r^{12} r^{13} r^{23} = r^{23} r^{13} r^{12}$ or, equivalently, all the maps $R := \tau_X r$ which satisfy the \emph{braid equation} $R^{12} R^{23} R^{12} = R^{23} R^{12} R^{23}$, where $\tau_X$ is the flip map. Over the last thirty years this problem has received a great deal of attention. For further details we refer to the monograph \cite{BES} and the references therein.

Throughout this paper we work with the braid equation, and by a \emph{solution} we mean a map $R \colon X \times X \to X \times X$ which satisfies the braid equation, with no further restriction; by means of the isomorphism of categories $R \mapsto \tau_X R$, all the results can be restated for the Yang--Baxter equation. Some care is needed with this dictionary: for instance, the unitary YB-solutions, i.e. those with $r^{21} r = \Id_{X \times X}$, where $r^{21} := \tau_X r \tau_X$, correspond to the involutive solutions of the braid equation.\footnote{In the literature the braid equation is often called the Yang--Baxter equation; this convention, which is contrary to the standard definitions \cite[Definitions 2.1.1 and 2.2.1]{lamrad}, may be a source of confusion.}

The strategy adopted has been to associate a solution with each object of various categories $\mathcal{C}$: $1$-cocycles \cite{etingof}, braiding operators \cite{LuYZ}, braided groups \cite{tak_2001}, (bi)racks \cite{PPZ},  skew left braces \cite{vendramin1}, dual weak braces \cite{MRS}, trusses \cite{brz}, post-groups \cite{bai_guo}, Kimura semigroups \cite{acm1}, P{\l}onka bi-magmas \cite{ACMv3} and, more recently, graphs \cite{MilAut}, partial orders \cite{Milposet} and partitions \cite{Mil}, to mention only a few. In most cases, this assignment is given by a functor $F \colon \mathcal{C} \to \mathcal{BR}$, where $\mathcal{C}$ is the category of the corresponding structures and $\mathcal{BR}$ is the category of all solutions of the braid equation. Unfortunately, as explained in \cite{ACM2}, there are very few results describing the essential image of such a functor, i.e. characterizing intrinsically, in terms of the map $R$ itself, the solutions which are isomorphic to $F(C)$ for some object $C$ of $\mathcal{C}$. We consider this problem crucial for the study of the equation.

Even in its set-theoretic form, Drinfel'd's problem has turned out to be very difficult, and the classification of all solutions is still wide open. Most of the literature has been centred on bijective \emph{non-degenerate} solutions introduced in \cite[Definition 1.1]{etingof}, i.e. bijective solutions $R \colon X \times X \to X \times X$ for which, writing $R(x, \, y) = \bigl( l_x (y), \, r_y (x) \bigr)$, all the maps $l_x$ and $r_y$ are bijective. We point out that a complete description of all bijective non-degenerate solutions was obtained by Soloviev as early as 2000: they are in one-to-one correspondence with \emph{faithful bijective cocycle $7$-tuples} \cite[Theorem 2.7]{soloviev}. Nevertheless, over the last decade, a large part of the literature on non-degenerate solutions has been devoted to skew left braces. Our starting point is the following question \cite[p.~45]{CMv1}:
\begingroup
\renewcommand{\theHequation}{question}
\begin{equation}\tag{Q}\eqlabel{question}
\text{\emph{which solutions of the braid equation actually arise from skew left braces?}}
\end{equation}
\endgroup
Answering it requires a clear answer to a more basic question:

\textbf{What is a skew left brace?} Recall that if $B$ and $A$ are two groups and $B \times A \to A$, $(b, \, a) \mapsto b \cdot a$, is an action of $B$ on $A$ by automorphisms, then a map $f \colon B \to A$ is called a \emph{crossed homomorphism}, or a \emph{$1$-cocycle}, if
\begin{equation}\eqlabel{crmor}
f (x y) = f (x) \bigl( x \cdot f(y) \bigr)
\end{equation}
for all $x$, $y \in B$ (see \cite[Section 3]{EM} or \cite[Theorem 7.1]{Machi}). Of course, if the action of $B$ on $A$ is trivial, then a crossed homomorphism is just a morphism of groups. The notion is more than a century old: crossed homomorphisms go back to Hilbert's Theorem 90 \cite[Satz 90]{Hilbert} and appear explicitly in its generalizations by Speiser \cite[Satz 1]{Speiser} and Noether \cite{Noether}, long before Eilenberg and Mac Lane placed them in the framework of the cohomology of groups \cite[Section 3, page 55]{EM}. Crossed homomorphisms have also been counted, beginning with P.~Hall \cite[Theorem 1.6]{Hall}; for more recent results, see \cite{ACNT}.

Assume now that the crossed homomorphism $f \colon B \to A$ is bijective, and denote by $\circ$ the multiplication of $B$. Transporting the group structure of $A$ to $B$ along $f$, i.e. putting $x + y := f^{-1} \bigl( f(x) \, f(y) \bigr)$ for all $x$, $y \in B$, we obtain a second group structure $(B, \, +)$ on the set $B$, and $f$ becomes the identity map of $B$, viewed as a crossed homomorphism from $(B, \, \circ)$ to $(B, \, +)$. Now, if we write $l_x (y) := f^{-1} \bigl( x \cdot f(y) \bigr)$, then $l_x$ is an automorphism of $(B, \, +)$, and the compatibility condition \equref{crmor} takes the form $x \circ y = x + l_x (y)$, for all $x$, $y \in B$. Since all the maps $l_x$ are automorphisms of $(B, \, +)$, this gives the following compatibility between the two group structures:
\begin{equation}\eqlabel{compslbin}
x \circ (y + z) = x \circ y - x + x \circ z, \qquad \text{for all} \,\, x, \, y, \, z \in B.
\end{equation}
Conversely, if $+$ and $\circ$ are two group structures on a set $B$ satisfying \equref{compslbin}, then the maps $l_x (y) := - x + x \circ y$ define an action of $(B, \, \circ)$ on $(B, \, +)$ by automorphisms, and the identity map of $B$ is a bijective crossed homomorphism from $(B, \, \circ)$ to $(B, \, +)$ with respect to this action (see \leref{identities}(1) and (2)). Hence, we obtain the notion of a \emph{skew left brace} $B = (B, \, +, \, \circ)$, which is thus an equivalent reformulation of that of a bijective crossed homomorphism
\cite[Definition 1.1 and Proposition 1.11]{vendramin1}. The axiom \equref{compslbin} already appears in the work of Andrunakievi\v{c} from 1948 \cite[p.~131]{Andr} and in Kurosh's lectures \cite[p.~69]{Kurosh}; see \cite{BNY}.  

Continuing to transport structures and maps along bijections, we see that the solution associated in \cite[Theorems 1 and 2]{LuYZ} with a bijective crossed homomorphism admits the following equivalent reformulation: if $B = (B, \, +, \, \circ)$ is a skew left brace, then the map
\begin{equation}\eqlabel{solslbin}
R_B \colon B\times B \to B\times B, \qquad  R_B (x, \, y) = \bigl( - x + x \circ y, \, \overline{(- x + x \circ y)} \circ x \circ y \bigr),
\end{equation}
where $\overline{z}$ is the inverse of $z$ in $(B, \, \circ)$, is a bijective non-degenerate solution \cite[Theorem 3.1]{vendramin1}. The assignment $B \mapsto (B, \, R_B)$ is a functor
\begin{equation}\eqlabel{functorulS}
\mathcal{S} \colon {\rm SLB} \to \mathcal{BR}, \qquad  \mathcal{S} (B) := (B, \,  R_B), \qquad  \mathcal{S} (f) := f
\end{equation}
from the category ${\rm SLB}$ of skew left braces to the category $\mathcal{BR}$ of all solutions; moreover, Freyd's adjoint functor theorem shows that $\mathcal{S}$ has a left adjoint
\cite[Corollary 3.10]{ACM2}
\begin{equation}\eqlabel{adjSLBaii}
\mathcal{B} \colon \mathcal{BR} \to {\rm SLB}, \qquad \mathcal{B} \dashv \mathcal{S}.
\end{equation}

To sum up, by a transport of structure along a bijection, a skew left brace is just an equivalent reformulation of a bijective crossed homomorphism ($1$-cocycle) of groups. This correspondence is functorial: the category ${\rm SLB}$ of skew left braces is equivalent to the category of bijective $1$-cocycles \cite[Remark 3.1]{ACM2}. In particular, the isomorphism classes of skew left braces are in one-to-one correspondence with those of bijective $1$-cocycles. The associated solutions are related in the same way. By \cite[Theorem 2]{LuYZ}, giving a bijective $1$-cocycle is equivalent to giving a braiding operator, and every braiding operator is a bijective solution of the braid equation \cite[Corollary 1]{LuYZ}. Thus, the solution \equref{solslbin} associated with a skew left brace is the transport, along the same bijection, of the solution associated by Lu, Yan and Zhu \cite[Theorems 1 and 2]{LuYZ} with a bijective $1$-cocycle.

\textbf{Which solutions does a skew left brace cover?} In light of the above discussion, it is natural to define the solutions \emph{arising from skew left braces} to be the objects of the essential image
of the above functor $\mathcal{S} \colon {\rm SLB} \to \mathcal{BR}$, i.e., those solutions $(X, \, R)$ of the braid equation that are isomorphic to $(B, \, R_B)$ for some skew left brace $B$. In this paper we give a complete answer to question \equref{question}. In elementary terms, it reads as follows:

\medskip
\noindent\textbf{Problem.} \emph{Given a set $X$ and a map $R \colon X \times X \to X \times X$, decide whether there exists a skew left brace $B$ such that $(X, \, R) \cong (B, \, R_B)$.}
\medskip

Our first result (\thref{recognition} and \prref{fibres}) is the following:

\begin{introthm}
Let $X$ be a set and $R \colon X \times X \to X \times X$, $R(x, \, y) = \bigl( l_x (y), \, r_y (x) \bigr)$, an arbitrary map. Then $(X, \, R)$ arises from a skew left brace if and only if there exists a group structure $(X, \, +)$ on $X$, not necessarily abelian, such that for all $x$, $y \in X$:
\[
l_x \in \Aut (X, \, +), \qquad l_{x + l_x (y)} = l_x l_y, \qquad l_{l_x (y)} \bigl( r_y (x) \bigr) = - l_x (y) + x + l_x (y).
\]
Moreover, $(X, \, +) \mapsto (X, \, +, \, \circ)$, where $x \circ y := x + l_x (y)$, is a bijection between the group structures with these properties and the skew left braces $B$ on the set $X$ with $R_B = R$, and the isomorphism classes of skew left braces whose solution is isomorphic to $(X, \, R)$ correspond bijectively to the orbits of ${\rm Aut} \, (X, \, R)$ on the set of these group structures.
\end{introthm}

A second, categorical, answer is given in terms of the adjoint pair of functors
$\mathcal{B} \dashv \mathcal{S}$: $(X, \, R)$ arises from a skew left brace if and only if there exists an ideal $I$ of the skew left brace $\mathcal{B} (X, \, R)$ such that the unit of the adjunction, followed by the canonical projection onto $\mathcal{B} (X, \, R)/I$, is bijective (\thref{exact}).

Theorem A has several immediate consequences (\seref{applications}). On a set with a prime number $p$ of elements, the flip map is the only solution arising from a skew left brace, and on a set with $p^2$ elements there are exactly two isomorphism classes of such solutions, although there are four non-isomorphic braces of order $p^2$. More generally, non-isomorphic skew left braces may have isomorphic, or even equal, solutions; for instance, the trivial skew left braces of the dihedral group $D_4$ and of the quaternion group $Q_8$ have isomorphic solutions (\exref{D4Q8}).

In \seref{lyubashenko} we show that Lyubashenko's solutions, the oldest and best known non-degenerate solutions, do not arise from skew left braces, with the sole exception of the flip map (\coref{lyub}).
As a special case, neither do the solutions $R(x, \, y) = (y + g_1, \, x + g_2)$ given by translations in an abelian group $G$, unless $g_1 = g_2 = 0$. For both families we determine the isomorphism classes and their number, and for the second one also the automorphism group of each solution.

Our second main result concerns the map
$$
\Psi \colon X \to \Sym{X} \times \Sym{X}, \qquad \Psi (x) := (l_x, \, r_x^{-1}),
$$
associated with a non-degenerate map $R \colon X \times X \to X \times X$, and the \emph{retraction} $\Ret (X, \, R)$, i.e. the quotient of $(X, \, R)$ by the equivalence relation $x \sim y \Leftrightarrow \Psi (x) = \Psi (y)$ \cite[Section 3.2]{etingof}, \cite[Definition 4.1]{JPZ}. If $R = R_B$, then $\Psi$ is a morphism of groups defined on $(B, \, \circ)$, whose kernel is the socle of $B$ \cite[Proposition 2.8]{Bach}; in particular, $\Psi (X)$ is a subgroup. This necessary condition turns out to be sufficient at the level of the retraction (\thref{retraction} and \coref{irretractable}).

\begin{introthm}
Let $(X, \, R)$ be a non-degenerate solution of the braid equation.
\begin{enumerate}[(1)]
\item If $\Psi (X)$ is a subgroup of $\Sym{X} \times \Sym{X}$, then $\Ret (X, \, R)$ arises from a skew left brace whose multiplicative group is isomorphic to $\Psi (X)$.
\item If $\Psi$ is injective, then $(X, \, R)$ arises from a skew left brace if and only if $\Psi (X)$ is a subgroup of $\Sym{X} \times \Sym{X}$; in this case there is exactly one skew left brace $B$ on the set $X$ with $R_B = R$.
\end{enumerate}
\end{introthm}

The existence of a skew left brace in Theorem B(1) can also be derived from the permutation skew left brace $\mathcal{G} (X, \, R)$ of \cite[Section 2]{CT}: if $\Psi (X)$ is a subgroup, then it is equal to $\mathcal{G} (X, \, R)$, and $\Psi$ induces an isomorphism between $\Ret (X, \, R)$ and the solution of this skew left brace (\rerefs{CT}(1)). Our \thref{retraction} is more general: it only uses two of the three identities which express the braid equation, so that it also applies to maps which are not solutions, it gives explicit formulas for both group structures on the retraction, and it leads to the uniqueness statement in Theorem B(2) and to the lifting criterion of \prref{lifting}.

Every solution on a finite set which arises from a skew left brace has the following properties, all of which can be read off the map $R$: $\Psi (X)$ is a subgroup and all the non-empty fibres of $\Psi$ are equipotent; the derived rack is a conjugation rack; the common fixed points of any set of maps $l_x$ form a set whose cardinality divides $|X|$; the set $U(R)$ of units of $R$ is non-empty, and every non-empty fibre of $\Psi$ has a multiple of $|U(R)|$ elements and meets the set of common fixed points of all the maps $l_x$ in either no element or exactly $|U(R)|$ elements (\prref{nec}). To summarize, \prref{notclosed}, \coref{nonvar} and \thref{family} read as follows:

\begin{introthm}
\begin{enumerate}[(1)]
\item The class of solutions arising from skew left braces is closed neither under sub-solutions nor under quotients; consequently, it is not a variety of algebras. Moreover, as a full subcategory of $\mathcal{BR}$, it is not even equivalent to a variety of algebras.
\item Let $m$ be a positive integer, $A$ a set with $m$ elements, $X := \bZ_4 \times \{0, \, 1\} \times A$, and let $a \in \Sym{X}$, $a (t, \, \varepsilon, \, \alpha) := (t + \varepsilon, \, \varepsilon, \, \alpha)$, and $\nu \colon X \to \bZ_4$, $\nu (t, \, \varepsilon, \, \alpha) := 2t + \varepsilon$. Then
\[
R (x, \, y) := \bigl( a^{\nu (x)} (y), \,\, a^{\nu (y)} (x) \bigr)
\]
is an involutive non-degenerate solution on a set with $8m$ elements which has all the properties listed above, but does not arise from a skew left brace.
\end{enumerate}
\end{introthm}

Finally, we return to the functor $\mathcal{S} \colon {\rm SLB} \to \mathcal{BR}$. It is neither full nor injective on isomorphism classes of objects: two non-isomorphic abelian groups on the same set, regarded as trivial braces, give the same solution. This is not satisfactory from a categorical point of view, and it can be remedied as follows (\thref{SLBembed}, \coref{SLBsub} and \coref{alguniv}):

\begin{introthm}
There is an explicit full embedding $B \mapsto (X_B, \, \mathcal{R}_B)$ of the category of bi-magmas into $\mathcal{BR}$, with values in idempotent solutions.

In particular, the category ${\rm SLB}$ of skew left braces is isomorphic to a full subcategory of the category of idempotent solutions of the braid equation, and the category $\mathcal{BR}$ of all solutions is alg-universal.
\end{introthm}

\textbf{The meaning of ``arises''.} We have made this notion precise because statements such as ``every non-degenerate solution arises from a skew left brace'' can be found in the literature, and their meaning depends on the sense given to the word ``arises''.

If ``arises'' is understood in the above sense, this statement does not hold: counterexamples were recently given in \cite[Example 3.5]{JP} and \cite[Proposition 3.2]{ACM2}, and many others are given in this paper. The simplest and best known of them is as old as the set-theoretic theory itself: it already appears in Drinfel'd's paper \cite{dr}, where it is attributed to Lyubashenko. Namely, if $f$ and $g$ are commuting permutations of a non-empty set $X$, then the non-degenerate solution $R_{f, g} (x, \, y) := \bigl( f(y), \, g(x) \bigr)$ arises from a skew left brace if and only if $f = g = \Id_X$, i.e. $R_{f, g}$ is the flip map (\coref{lyub}). For $g \neq f^{-1}$, this was already shown in \cite[Example 3.5]{JP}.

What holds in general is a weaker relation: the skew left brace $\mathcal{B} (X, \, R)$ associated with a solution $(X, \, R)$ via the functor $\mathcal{B} \colon \mathcal{BR} \to {\rm SLB}$ comes with a canonical map $\eta \colon X \to \mathcal{B} (X, \, R)$, which is a morphism of solutions. But $\eta$ is just the unit of the adjunction \equref{adjSLBaii}, and it need not be injective (\exref{etanoninj}). The situation is similar to that of monoids and groups: the forgetful functor from groups to monoids has a left adjoint, which assigns to a monoid $M$ its enveloping group $G(M)$, and the unit $M \to G(M)$ is a morphism of monoids which need not be injective; this, of course, does not mean that every monoid arises from a group. Moreover, the skew left brace $\mathcal{B} (X, \, R)$ is infinite, for any solution with $X \neq \emptyset$ (\prref{infinit}).

Table~\ref{tab:count} shows that the solutions arising from skew left braces form a very small part even of the class of all non-degenerate solutions: for instance, only $1$ of the $4\,606\,176$ isomorphism classes of non-degenerate solutions on a set with $7$ elements arises from a skew left brace. This is not a phenomenon of small orders: the proportion of the isomorphism classes of non-degenerate solutions on a set with $n$ elements which arise from skew left braces tends to $0$ as $n \to \infty$, even if only involutive non-degenerate solutions are counted (\prref{asymptotic}). Thus, the solutions that do not arise from skew left braces form the overwhelming majority, and they deserve to be studied in their own right.

\begin{table}[!ht]
\centering
\small
\setlength{\abovecaptionskip}{4pt}
\setlength{\tabcolsep}{4.5pt}
\begin{tabular}{lrrrrrrr}
\toprule
$n = |X|$ & 1 & 2 & 3 & 4 & 5 & 6 & 7\\
\midrule
all non-degenerate solutions & 1 & 4 & 26 & 253 & 3\,607 & 100\,666 & 4\,606\,176\\
non-degenerate $\BLS$-solutions & 1 & 4 & 20 & 207 & 3\,061 & 88\,108 & $4\,286\,509$\\
derived solutions of racks & 1 & 2 & 6 & 19 & 74 & 353 & 2\,080\\
solutions arising from skew left braces & 1 & 1 & 1 & 2 & 1 & 6 & 1\\
\bottomrule
\end{tabular}
\caption{Isomorphism classes of non-degenerate solutions on a set with $n$ elements.}
\label{tab:count}
\end{table}

The first row is taken from \cite[Tables 2.1 and 3.2]{AMV}, and the last row follows from \coref{prime} and \prref{psquare}, except for the trivial case $n = 1$ and the entry $n = 6$, which was obtained with a Python program.
The row $\BLS$ counts a special class of non-degenerate solutions parameterized by the category of P{\l}onka bi-magmas introduced in \cite{ACMv3} (see also \cite[Theorem 2.4]{ACM2}); its entries for $n \leq 5$ are taken from \cite[Section 3, Table 5]{Mil}, while the entries for $n = 6$ and $n = 7$ are new and were computed by computer programs. The row of racks counts the derived (non-degenerate) solutions $R(x, \, y) = (y, \, x \dl y)$ of the racks $(X, \, \dl)$, first considered by Brieskorn \cite{Brieskorn} four years before Drinfel'd formulated the problem; it is taken from \cite[Table 1]{VY}, since two derived solutions are isomorphic if and only if the corresponding racks are isomorphic.

\textbf{Beyond non-degenerate solutions.} We believe that restricting the study to non-degenerate solutions is too narrow, if one wishes to give an answer as complete as possible to Drinfel'd's problem. Every non-degenerate solution is bijective \cite[Corollary 3.4]{JP}, while the natural aim of the theory is the classification of all bijective solutions. Table~\ref{tab:bij} gives, for sets $X$ with a small number of elements, the numbers of isomorphism classes of all bijective, non-degenerate or involutive solutions (an asterisk indicates an entry which we have not computed).

\begin{table}[!ht]
\centering
\small
\setlength{\abovecaptionskip}{4pt}
\setlength{\tabcolsep}{4.5pt}
\begin{tabular}{lrrrrrrr}
\toprule
$n = |X|$ & 1 & 2 & 3 & 4 & 5 & 6 & 7\\
\midrule
bijective solutions & 1 & 5 & 29 & 330 & 4\,395 & $*$ & $*$\\
non-degenerate solutions & 1 & 4 & 26 & 253 & 3\,607 & 100\,666 & 4\,606\,176\\
involutive solutions & 1 & 3 & 8 & 64 & 342 & 15\,574 & $*$\\
\bottomrule
\end{tabular}
\caption{Isomorphism classes of bijective/non-degenerate/involutive solutions on $X$ with $|X|=n$.}
\label{tab:bij}
\end{table}

Already for $|X| = 5$ there are $788$ isomorphism classes of bijective solutions which are ``degenerate''. We emphasize that the word ``degenerate'' should not be understood here in a pejorative sense. For instance, a large class of bijective solutions, which are degenerate as soon as $|X| \geq 3$, was recently constructed in \cite[Theorem 2.2]{Mil}. Moreover, these solutions are involutive, i.e. $\tau_X R$ is a unitary Yang--Baxter solution; at the end of \cite[Section 9]{dr}, Drinfel'd asked that at least the \emph{unitary solutions}, which are of interest in the theory of quantum groups, be described.

The paper is organized as follows. \seref{prel} collects the preliminaries on solutions, derived racks and skew left braces. \seref{recognition} contains the two recognition theorems and their applications. \seref{retraction} is devoted to the retraction and to the necessary conditions which are not sufficient, \seref{embedding} to the full embedding of ${\rm SLB}$ into $\mathcal{BR}$, and \seref{conclusion} to some open questions.

\section{Preliminaries}\selabel{prel}

Given a set $X$, we denote by $\Id_X$ the identity map of $X$, by $\Sym{X}$ the group of permutations of $X$ and by $\tau_X \colon X\times X \to X \times X$ the flip map, $\tau_X (x, \, y) = (y, \, x)$. Composition of maps is denoted by juxtaposition, since the symbol $\circ$ is reserved for the multiplication of a skew left brace. For a set $S$ of maps $X \to X$ we write
$$
\Fix (S) := \{ x \in X \mid f(x) = x, \,\, \text{for all} \,\, f \in S \}.
$$
For a map $R\colon X \times X \to X\times X$ let $R^{12} := R \times \Id_X$ and $R^{23} := \Id_X \times R$; $R$ is a solution of the \emph{braid equation} if
\begin{equation}\eqlabel{braid}
R^{12} R^{23} R^{12} = R^{23} R^{12} R^{23},
\end{equation}
and $R$ is involutive if $R^2 = \Id_{X \times X}$. It is well known that $R$ is a solution of the braid equation if and only if $r := \tau_X R$ is a solution of the Yang--Baxter equation $r^{12} r^{13} r^{23} = r^{23} r^{13} r^{12}$, where $r^{13}$ acts on the first and third components, and $(X, \, R) \mapsto (X, \, \tau_X R)$ is an isomorphism between the corresponding categories. The category of all solutions of the braid equation (resp. of the Yang--Baxter equation) will be denoted by $\mathcal{BR}$ (resp. $\mathcal{YB}$).

Throughout this paper, a \emph{solution} is a pair $(X, \, R)$, where $R$ is a solution of the braid equation on the set $X$; all the results can be restated for the Yang--Baxter equation by means of
this isomorphism. A map $R \colon X \times X \to X \times X$ will always be written as
\begin{equation}\eqlabel{lr}
R(x, \, y) = \bigl( l_x (y), \, r_y (x) \bigr), \qquad x, \, y \in X,
\end{equation}
where $l_x$, $r_y \colon X \to X$ are maps, and we put $\Lambda (R) := \{ l_x \mid x \in X \}$. The map $R$ is \emph{left non-degenerate} if all the maps $l_x$ are bijective, and \emph{non-degenerate} if all the maps $l_x$ and $r_y$ are bijective \cite[Definition 1.1]{etingof}. Every non-degenerate solution is bijective \cite[Corollary 3.4]{JP}.

Let $R' \colon X' \times X' \to X' \times X'$ be another map, with components $l'_x$, $r'_y$. A \emph{morphism} $(X, \, R) \to (X', \, R')$ is a map $\sigma \colon X \to X'$ such that $(\sigma \times \sigma) R = R' (\sigma \times \sigma)$, that is
\begin{equation}\eqlabel{morcomp}
\sigma \, l_x = l'_{\sigma (x)} \, \sigma \qquad \text{and} \qquad \sigma \, r_y = r'_{\sigma (y)} \, \sigma, \qquad \text{for all} \,\, x, \, y \in X;
\end{equation}
these are the morphisms of the categories $\mathcal{BR}$ and $\mathcal{YB}$. An \emph{isomorphism} is a bijective morphism; in this case $R$ is a solution if and only if $R'$ is. We denote by ${\rm Aut} \, (X, \, R)$ the group of all isomorphisms $(X, \, R) \to (X, \, R)$. Evaluating both sides of \equref{braid} at $(x, \, y, \, z)$ we obtain the braid equation in terms of components:

\begin{lemma}\lelabel{bcomp}
A map $R \colon X \times X \to X \times X$  written as in \equref{lr} is a solution of the braid equation if and only if for all $x$, $y$, $z\in X$:
\begin{align}
l_x l_y &= l_{l_x (y)} \, l_{r_y (x)}, \eqlabel{B1}\\
r_{l_{r_y (x)} (z)} \bigl( l_x (y) \bigr) &= l_{r_{l_y (z)} (x)} \bigl( r_z (y) \bigr), \eqlabel{B2}\\
r_z r_y &= r_{r_z (y)} \, r_{l_y (z)}. \eqlabel{B3}
\end{align}
\end{lemma}

\textbf{The derived rack.} A \emph{rack} is a set $X$ with a binary operation $\dl$ such that all the maps $x \mapsto x \dl y$ are bijective and $(x \dl y) \dl z = (x \dl z) \dl (y \dl z)$, for all $x$, $y$, $z\in X$. The basic example is the \emph{conjugation rack} of a group $(G, \, +)$, written additively although it need not be abelian:
\begin{equation}\eqlabel{conj}
x \dl y := - y + x + y, \qquad x, \, y \in G.
\end{equation}
Let $R \colon X \times X \to X \times X$ be a left non-degenerate map. Following \cite{soloviev}, the \emph{derived operation} of $R$ is
\begin{equation}\eqlabel{derivat}
x \dl y := l_y \Bigl( r_{l_x^{-1} (y)} (x) \Bigr), \qquad \text{i.e.} \qquad x \dl l_x (y) = l_{l_x (y)} \bigl( r_y (x) \bigr), \qquad x, \, y \in X.
\end{equation}
If $(X, \, R)$ is a bijective left non-degenerate solution, then $(X, \, \dl)$ is a rack, called the \emph{derived rack} of $(X, \, R)$ \cite{LV, soloviev}.
We shall only need the following facts, which are known: part (1) is \cite[Proposition 5.7(3)]{LV}, stated there for solutions, and part (2) is Rump's correspondence between left non-degenerate involutive solutions and cycle sets \cite[Proposition 1]{rump}, written in terms of the maps $l_x$. We include short proofs, since our conventions are different.

\begin{lemma}\lelabel{derived}
Let $R \colon X \times X \to X \times X$ be a left non-degenerate map. Then:
\begin{enumerate}[(1)]
\item $R$ is involutive if and only if $x \dl y = x$, for all $x$, $y\in X$.
\item If $R$ is involutive, then $R$ is a solution of the braid equation if and only if \equref{B1} holds.
\end{enumerate}
\end{lemma}

\begin{proof}
(1) The map $J \colon X \times X \to X \times X$, $J(x, \, y) := \bigl( x, \, l_x (y) \bigr)$, is bijective, and by \equref{derivat}
\[
J R (x, \, y) = \Bigl( l_x (y), \,\, l_{l_x (y)} \bigl( r_y (x) \bigr) \Bigr) = \bigl( l_x (y), \,\, x \dl l_x (y) \bigr) = \widetilde{R} J (x, \, y), \qquad \text{where} \quad \widetilde{R} (x, \, y) := (y, \, x \dl y).
\]
Hence $R$ is involutive if and only if $\widetilde{R}$ is. Since $\widetilde{R}^{\,2} (x, \, y) = \bigl( x \dl y, \, y \dl (x \dl y) \bigr)$, this happens if and only if $x \dl y = x$ for all $x$, $y \in X$.

(2) If $R$ is a solution, then \equref{B1} holds by \leref{bcomp}. Conversely, assume that $R$ is involutive and satisfies \equref{B1}. By (1) and \equref{derivat}, $l_{l_x (y)} \bigl( r_y (x) \bigr) = x$, for all $x$, $y \in X$. Consider the bijection $J_3 \colon X^3 \to X^3$, $J_3 (x, \, y, \, z) := \bigl( x, \, l_x (y), \, l_x l_y (z) \bigr)$. Then
\begin{align*}
J_3 R^{12} (x, \, y, \, z) &= \Bigl( l_x (y), \,\, l_{l_x (y)} \bigl( r_y (x) \bigr), \,\, l_{l_x (y)} l_{r_y (x)} (z) \Bigr) = \bigl( l_x (y), \, x, \, l_x l_y (z) \bigr) = \tau_X^{12} J_3 (x, \, y, \, z),\\
J_3 R^{23} (x, \, y, \, z) &= \Bigl( x, \,\, l_x l_y (z), \,\, l_x l_{l_y (z)} \bigl( r_z (y) \bigr) \Bigr) = \bigl( x, \, l_x l_y (z), \, l_x (y) \bigr) = \tau_X^{23} J_3 (x, \, y, \, z),
\end{align*}
where \equref{B1} was used in the first line. Thus $R^{12} = J_3^{-1} \tau_X^{12} J_3$ and $R^{23} = J_3^{-1} \tau_X^{23} J_3$, and \equref{braid} for $R$ follows from the same equation for the flip map $\tau_X$.
\end{proof}

\textbf{Skew left braces.} Recall \cite[Definition 1.1]{vendramin1} that a \emph{skew left brace} structure on the set $X$ is a triple $B = (X, \, +, \, \circ)$ such that $(X, \, +)$ and $(X, \, \circ)$ are groups and
\begin{equation}\eqlabel{slb}
x \circ (y + z) = x \circ y - x + x \circ z, \qquad \text{for all} \,\, x, \, y, \, z \in X.
\end{equation}
The additive group $(X, \, +)$ is written additively although it need not be abelian, and $\overline{x}$ denotes the inverse of $x$ in the \emph{multiplicative group} $(X, \, \circ)$. The two groups have the same neutral element $0$ \cite[Lemma 1.7]{vendramin1}. A skew left brace is a \emph{brace} if $(X, \, +)$ is abelian, and it is \emph{trivial} if $x \circ y = x + y$, for all $x$, $y \in X$. We denote by ${\rm SLB}$ the category of all skew left braces, with morphisms defined in the obvious way: a morphism of skew left braces $f \colon (X, \, +, \, \circ) \to (X', \, +', \, \circ')$ is a map $f \colon X \to X'$ which is a morphism of groups both from $(X, \, +)$ to $(X', \, +')$ and from $(X, \, \circ)$ to $(X', \, \circ')$.

For any skew left brace $B = (X, \, +, \, \circ)$, the map $R_B \colon X \times X \to X\times X$ defined by
\begin{equation}\eqlabel{lrB}
R_B (x, \, y) := \bigl( l_x (y), \, r_y (x) \bigr), \qquad l_x (y) := - x + x \circ y, \qquad r_y (x) := \overline{l_x (y)} \circ x \circ y,
\end{equation}
is a bijective non-degenerate solution of the braid equation \cite[Theorem 3.1]{vendramin1}, which is, \emph{mutatis mutandis}, the solution associated in \cite[Theorems 1 and 2]{LuYZ} with a bijective crossed homomorphism (a bijective $1$-cocycle), via the transport of structure described in the Introduction.

The assignment $B \mapsto (B, \, R_B)$ is functorial: every morphism of skew left braces is a morphism between the corresponding solutions. Since the category ${\rm SLB}$ of skew left braces and the category $\mathcal{BR}$ of all solutions of the braid equation are (isomorphic to) varieties of algebras, and the functor
\begin{equation}\eqlabel{functorSa}
\mathcal{S} \colon {\rm SLB} \to \mathcal{BR}, \qquad \mathcal{S} (B) := (B, \, R_B), \qquad \mathcal{S} (g) := g,
\end{equation}
respects underlying sets, Freyd's adjoint functor theorem shows that $\mathcal{S}$ has a left adjoint
\begin{equation}\eqlabel{adjSLBa}
\mathcal{B} \colon \mathcal{BR} \to {\rm SLB}, \qquad \mathcal{B} \dashv \mathcal{S}.
\end{equation}
We stress that there is nothing new here: the adjunction \equref{adjSLBa} is a direct application of Freyd's theorem, in the form of \cite[Corollary 3.4]{ACM2}. The adjunction \equref{adjSLBa} is far from being an equivalence of categories: its unit need not be injective (\exref{etanoninj}), and the functor $\mathcal{S} \colon {\rm SLB} \to \mathcal{BR}$ is not essentially surjective \cite[Proposition 3.2]{ACM2}. Moreover, $\mathcal{S}$ is not an embedding: two non-isomorphic abelian groups on the same set, regarded as trivial braces, give the same solution, namely the flip map. Indeed, the solution of the trivial skew left brace of a group $(X, \, +)$ is $R (x, \, y) = (y, \, - y + x + y)$; it is the flip map if $(X, \, +)$ is abelian.

Writing the adjunction $\mathcal{B} \dashv \mathcal{S}$ in the equivalent language of universal arrows \cite[Theorem 3.6.1]{Ago}, we have: for any solution $(X, \, R)$ there exist a skew left brace
$\mathcal{B} (X, \, R)$ and a morphism of solutions
$$
\eta = \eta_{(X, R)} \colon (X, \, R) \to \mathcal{S} \bigl( \mathcal{B} (X, \, R) \bigr) = \bigl( \mathcal{B} (X, \, R), \, R_{\mathcal{B} (X, R)} \bigr),
$$
the unit of the adjunction, such that: for any skew left brace $B'$ and any morphism of solutions $\theta \colon (X, \, R) \to \mathcal{S} (B') = (B', \, R_{B'})$, there exists a unique morphism of skew left braces
$u \colon \mathcal{B} (X, \, R) \to B'$ such that
\begin{equation}\eqlabel{univ}
\mathcal{S} (u) \, \eta = \theta, \qquad \text{i.e.} \qquad u \, \eta = \theta,
\end{equation}
since $\mathcal{S} (u) = u$ as maps \cite[Corollary 3.10]{ACM2}.

\begin{remark} \relabel{universal}
This reformulation of the adjunction \equref{adjSLBa}, implicit in \cite[Theorem 9]{LuYZ} and \cite[Theorem 4.5]{smo_ven} for bijective non-degenerate solutions and established for \emph{all} solutions in \cite[Corollary 3.10]{ACM2}, does not by itself imply that a solution arises from a skew left brace: as explained in the Introduction, the unit of the adjunction $\mathcal{B} \dashv \mathcal{S}$ need not be injective.
\end{remark}

\begin{proposition}\prlabel{infinit}
Let $(X, \, R)$ be an arbitrary solution of the braid equation with $X \neq \emptyset$. Then the skew left brace $\mathcal{B} (X, \, R)$ is infinite.
\end{proposition}

\begin{proof}
Let $(X, \, R)$ be a solution and consider the constant map $\theta \colon X \to \bZ$, $\theta (x) := 1$. Both $(\theta \times \theta) R$ and $\tau_{\bZ} (\theta \times \theta)$ are the constant map with value $(1, \, 1)$, so $\theta$ is a morphism from $(X, \, R)$ to the flip map of $\bZ$, which is the solution of the trivial brace $(\bZ, \, +, \, +)$.

Hence there is a unique morphism of skew left braces $u \colon \mathcal{B} (X, \, R) \to (\bZ, \, +, \, +)$ such that $u \, \eta = \theta$. In particular, $u$ is a morphism of groups from the additive group of
$\mathcal{B} (X, \, R)$ to $(\bZ, \, +)$, so its image is a subgroup of $(\bZ, \, +)$; this subgroup contains $u \bigl( \eta (x) \bigr) = \theta (x) = 1$, for any $x \in X$, and therefore it is the whole of $\bZ$. Thus $u$ is surjective, and $\mathcal{B} (X, \, R)$ is infinite.
\end{proof}

If $B$ is a skew left brace on a set $X$ and $\theta \colon X \to Y$ is a bijection, we denote by $\theta_* (B)$ the skew left brace on $Y$ obtained by transport of structure; then $\theta \colon B \to \theta_* (B)$ is an isomorphism of skew left braces and
\begin{equation}\eqlabel{transport}
R_{\theta_*(B)} = (\theta \times \theta) \, R_B \, (\theta \times \theta)^{-1}.
\end{equation}

We shall use the following well-known identities. Parts (1) and (2) are \cite[Proposition 1.9 and Corollary 1.10]{vendramin1}, written additively, while (3)--(5) are among the axioms of a braiding operator
on the group $(X, \, \circ)$ in the sense of \cite[Section 2]{LuYZ}, which are verified in the proof of \cite[Theorem 3.1]{vendramin1}. Since the conventions in the literature differ, we include the short proofs.

\begin{lemma}\lelabel{identities}
Let $B = (X, \, +, \, \circ)$ be a skew left brace and $l_x$, $r_y$ the components \equref{lrB} of $R_B$. Then, for all $x$, $y$, $z \in X$:
\begin{enumerate}[(1)]
\item $l_x \in \Aut (X, \, +)$ and $x \circ y = x + l_x (y)$;
\item $l_{x \circ y} = l_x l_y$; in particular, $l_0 = \Id_X$, $l_x (\overline{x}) = - x$ and $l_x^{-1} (x) = - \overline{x}$;
\item $x \circ y = l_x (y) \circ r_y (x)$, and hence $l_x l_y = l_{l_x (y)} \, l_{r_y (x)}$;
\item $l_x (y \circ z) = l_x (y) \circ l_{r_y (x)} (z)$;
\item $r_{y \circ z} = r_z r_y$; in particular, $r_0 = \Id_X$.
\end{enumerate}
\end{lemma}

\begin{proof}
(1) The second formula is the definition of $l_x$. By \equref{slb}, $l_x (y + z) = - x + x \circ y - x + x \circ z = l_x (y) + l_x (z)$, and $l_x$ is bijective since $y \mapsto x \circ y$ is.

(2) Using (1) twice, we obtain
\[
x + l_x (y) + l_{x \circ y} (z) = (x \circ y) \circ z = x \circ (y \circ z) = x + l_x \bigl( y + l_y (z) \bigr) = x + l_x (y) + l_x l_y (z),
\]
hence $l_{x \circ y} (z) = l_x l_y (z)$. Then $l_0 = l_0 l_0$ gives $l_0 = \Id_X$. The equality $x \circ \overline{x} = 0$ reads $x + l_x (\overline{x}) = 0$, i.e. $l_x (\overline{x}) = - x$, and applying the automorphism $l_x^{-1}$ we get $l_x^{-1} (x) = - \overline{x}$.

(3) The first formula is the definition of $r_y (x)$, and the second one follows by applying (2) to both sides.

(4) By (1) and (3), $l_x (y \circ z) = l_x \bigl( y + l_y (z) \bigr) = l_x (y) + l_{l_x (y)} l_{r_y (x)} (z) = l_x (y) \circ l_{r_y (x)} (z)$.

(5) By (4), $\overline{l_x (y \circ z)} = \overline{l_{r_y (x)} (z)} \circ \overline{l_x (y)}$, and therefore
\[
r_{y \circ z} (x) = \overline{l_x (y \circ z)} \circ x \circ y \circ z = \overline{l_{r_y (x)} (z)} \circ r_y (x) \circ z = r_z \bigl( r_y (x) \bigr).
\]
Finally, $r_0 (x) = \overline{l_x (0)} \circ x \circ 0 = x$, since $l_x (0) = 0$.
\end{proof}

\begin{example}\exlabel{etanoninj}
The unit $\eta$ of the adjunction \equref{adjSLBa} need not be injective, even for a non-degenerate solution. Let $X := \{0, \, 1\}$, $g := (0 \, 1) \in \Sym{X}$ and $R (x, \, y) := \bigl( y, \, g (x) \bigr)$, i.e. $l_x = \Id_X$ and $r_y = g$, for all $x$, $y \in X$. Let $B$ be a skew left brace and $\theta \colon (X, \, R) \to (B, \, R_B)$ a morphism of solutions. Since $R(0, \, 0) = (0, \, 1)$, we have $R_B \bigl( \theta(0), \, \theta(0) \bigr) = \bigl( \theta(0), \, \theta(1) \bigr)$. Thus, by \leref{identities}(3),
\[
\theta(0) \circ \theta(0) = \theta(0) \circ \theta(1),
\]
whence $\theta(0) = \theta(1)$. In particular, $\eta(0) = \eta(1)$.
\end{example}

Following \cite[Definition 2.1]{vendramin1}, an \emph{ideal} of a skew left brace $B = (X, \, +, \, \circ)$ is a normal subgroup $I$ of $(X, \, \circ)$ such that $x + I = I + x$ and $l_x (I) \subseteq I$, for all $x \in X$. In this case $I$ is also a normal subgroup of $(X, \, +)$ and $x \circ I = x + I$, for all $x \in X$ \cite[Lemma 2.3]{vendramin1}. Thus the cosets of $I$ with respect to the two operations coincide, and $B/I$, with the induced operations, is a skew left brace, called the \emph{quotient} of $B$ by $I$; the canonical projection $q \colon B \to B/I$ is a morphism of skew left braces. Conversely, if $f \colon B \to B'$ is a morphism of skew left braces, then it is easy to see that $f^{-1} (0)$ is an ideal of $B$. Since skew left braces form a variety of algebras, a surjective morphism of skew left braces $u \colon B \to B'$ induces an isomorphism $B/u^{-1} (0) \cong B'$ \cite[Chapter II, Theorem 6.12]{buris}.

The \emph{socle} of a skew left brace $B = (X, \, +, \, \circ)$ is
\begin{equation}\eqlabel{socle}
\Soc (B) := \{ a \in X \mid l_a = \Id_X \,\, \text{and} \,\, a + x = x + a, \,\, \text{for all} \,\, x \in X \}.
\end{equation}

It is an ideal of $B$ \cite[Lemma 2.5]{vendramin1}; in particular, the quotient $B/\Soc (B)$ is a skew left brace. The central notion of this paper is the following.

\begin{definition}\delabel{arise}
Let $X$ be a set and $R \colon X \times X \to X \times X$ a map. We say that $(X, \, R)$ \emph{arises from a skew left brace} if there exist a skew left brace $B$, with underlying set $Y$, and a bijection $\theta \colon X \to Y$ such that $(\theta \times \theta) R = R_B (\theta \times \theta)$.
\end{definition}

In this case $R$ is a bijective non-degenerate solution of the braid equation, since $R_B$ is. Moreover, $R = R_{\theta^{-1}_* (B)}$ by \equref{transport}. Hence $(X, \, R)$ arises from a skew left brace if and only if there exists a skew left brace structure $B$ on the set $X$ itself such that $R = R_B$; this is the form in which the problem will be studied. In categorical terms, $(X, \, R)$ arises from a skew left brace if and only if it belongs to the essential image of the functor $\mathcal{S} \colon {\rm SLB} \to \mathcal{BR}$, i.e. the full subcategory of $\mathcal{BR}$ consisting of all objects isomorphic to some $\mathcal{S} (B)$.

\section{The recognition theorems. Applications}\selabel{recognition}

In this section we give two theorems describing the essential image of the functor $\mathcal{S} \colon {\rm SLB} \to \mathcal{BR}$, that is, the solutions of the braid equation which are isomorphic to the solution of a skew left brace. The first one (\thref{recognition}) describes these solutions explicitly and intrinsically: it suffices to look for a group structure on the set $X$ itself which satisfies three explicit conditions. The second one (\thref{exact}) is formulated in terms of the unit of the adjunction \equref{adjSLBa}. We start with the definition of the three conditions.

\begin{definition}\delabel{compatible}
Let $R \colon X \times X \to X \times X$ be a map, written as in \equref{lr}. A group structure $(X, \, +)$ on the set $X$, not necessarily abelian, is called \emph{$R$-compatible} if for all $x$, $y \in X$:
\begin{align}
& l_x \in \Aut (X, \, +), \tag{C1}\label{eq:C1}\\
& l_{x + l_x (y)} = l_x l_y, \tag{C2}\label{eq:C2}\\
& l_{l_x (y)} \bigl( r_y (x) \bigr) = - l_x (y) + x + l_x (y). \tag{C3}\label{eq:C3}
\end{align}
We denote by $\Comp (R)$ the set of all $R$-compatible group structures on $X$.
\end{definition}

\begin{example}\exlabel{compex}
(1) For the flip map $\tau_X$ we have $l_x = r_y = \Id_X$, for all $x$, $y \in X$. Thus \equref{C1} and \equref{C2} hold for any group structure on $X$, while \equref{C3} becomes $x = - y + x + y$, for all $x$, $y \in X$. Hence $\Comp (\tau_X)$ is the set of all abelian group structures on $X$.

(2) For the identity map $R = \Id_{X \times X}$ we have $l_x (y) = x$, for all $x$, $y \in X$. If $|X| \geq 2$, then no $l_x$ is injective, so \equref{C1} fails and $\Comp (\Id_{X \times X}) = \emptyset$.

(3) Let $f$, $g \colon X \to X$ be two maps and $R_{f, g} (x, \, y) := \bigl( f(y), \, g(x) \bigr)$, i.e. $l_x = f$ and $r_y = g$, for all $x$, $y \in X$; if $f$ and $g$ are commuting permutations, these are Lyubashenko's solutions \cite{dr}. Let $(X, \, +) \in \Comp (R_{f, g})$, with neutral element $0$. By \equref{C1}, $f$ is bijective, and \equref{C2} gives $f = l_{x + f(y)} = l_x l_y = f^2$, hence $f = \Id_X$. Now \equref{C3}, written for $y = 0$, reads $g(x) = x$, for all $x \in X$. Thus $\Comp (R_{f, g}) = \emptyset$, unless $f = g = \Id_X$, in which case $R_{f, g} = \tau_X$ and $\Comp (R_{f, g})$ is described in (1).
\end{example}

Let $R \colon X \times X \to X \times X$ be a map, written as in \equref{lr}. For $(X, \, +) \in \Comp (R)$ we define
\begin{equation}\eqlabel{astdot}
x \circ_+ y := x + l_x (y), \qquad x, \, y \in X, \qquad \text{and} \qquad B_+ := (X, \, +, \, \circ_+).
\end{equation}

\begin{theorem}\thlabel{recognition}
Let $X$ be a set and $R \colon X \times X \to X \times X$ an arbitrary map. Then:
\begin{enumerate}[(1)]
\item If $(X, \, +) \in \Comp (R)$, then $B_+$ is a skew left brace and $R_{B_+} = R$.
\item If $B = (X, \, +, \, \circ)$ is a skew left brace such that $R_B = R$, then $(X, \, +) \in \Comp (R)$ and $B = B_+$.
\end{enumerate}
Consequently, $(X, \, +) \mapsto B_+$ is a bijection between $\Comp (R)$ and the set of all skew left brace structures $B$ on the set $X$ such that $R_B = R$.

In particular, $(X, \, R)$ arises from a skew left brace if and only if $\Comp (R) \neq \emptyset$.
\end{theorem}

\begin{proof}
(1) Let $(X, \, +) \in \Comp (R)$, with neutral element $0$, and write $\circ := \circ_+$. By \equref{C1}, $l_x (0) = 0$ for all $x \in X$, and \equref{C2} for $x = y = 0$ gives $l_0 = l_0 l_0$, hence $l_0 = \Id_X$. Therefore $0 \circ y = y$ and $x \circ 0 = x$. The operation $\circ$ is associative: by \equref{C2} and \equref{C1},
\[
(x \circ y) \circ z = x + l_x (y) + l_{x + l_x (y)} (z) = x + l_x (y) + l_x l_y (z) = x + l_x \bigl( y + l_y (z) \bigr) = x \circ (y \circ z).
\]
Moreover, $x \circ l_x^{-1} (- x) = x - x = 0$, so every element of the monoid $(X, \, \circ)$ has a right inverse; hence $(X, \, \circ)$ is a group. The compatibility \equref{slb} follows from \equref{C1}:
\[
x \circ (y + z) = x + l_x (y) + l_x (z) = \bigl( x + l_x (y) \bigr) - x + \bigl( x + l_x (z) \bigr) = x \circ y - x + x \circ z.
\]
Thus $B_+$ is a skew left brace; so far \equref{C3} has not been used. By \equref{lrB}, the first component of $R_{B_+} (x, \, y)$ is $- x + x \circ y = l_x (y)$. For the second one, put $c := l_x (y)$. By \equref{C3},
\[
c \circ r_y (x) = c + l_c \bigl( r_y (x) \bigr) = c - c + x + c = x \circ y,
\]
hence $r_y (x) = \overline{c} \circ x \circ y$, which is the second component of $R_{B_+} (x, \, y)$. Thus $R_{B_+} = R$.

(2) By \leref{identities}(1), \equref{C1} holds and $x \circ y = x + l_x (y)$, i.e. $\circ = \circ_+$ and $B = B_+$. Now \equref{C2} is \leref{identities}(2). Finally, let $c := l_x (y)$. By \leref{identities}(3) and (1),
\[
c + l_c \bigl( r_y (x) \bigr) = c \circ r_y (x) = x \circ y = x + c,
\]
which is \equref{C3}. The last statements follow from (1), (2) and the discussion after \deref{arise}.
\end{proof}

\begin{remarks}\relabel{recognition}
(1) If \equref{C1} holds, then every $l_x$ is bijective, and replacing $y$ by $l_x^{-1} (y)$ in \equref{C3} we see, using \equref{derivat}, that \equref{C3} is equivalent to
\begin{equation}\eqlabel{C3rack}
x \dl y = - y + x + y, \qquad \text{for all} \,\, x, \, y \in X.
\end{equation}
Thus \equref{C3} says that the derived operation of $R$ is the conjugation rack \equref{conj} of the group $(X, \, +)$. In particular, for any skew left brace $B$, the derived rack of $R_B$ is the conjugation rack of the additive group of $B$.

(2) If $X$ is finite, \thref{recognition} is an effective criterion: there are finitely many group structures on $X$, and \equref{C1}--\equref{C3} are finite checks. Thus, deciding whether a finite solution, given by its table, arises from a skew left brace is a problem in the class NP, a compatible group structure being a certificate which can be checked in polynomial time.
\end{remarks}

Different skew left braces may have isomorphic solutions. \thref{recognition} allows us to measure how much information is lost by passing from $B$ to $R_B$. For a bijection $\varphi \colon X \to X$ and a group structure $(X, \, +)$, let $(X, \, +^\varphi)$ be the transported group structure, $x +^\varphi y := \varphi \bigl( \varphi^{-1} (x) + \varphi^{-1} (y) \bigr)$.

\begin{proposition}\prlabel{fibres}
Let $R \colon X \times X \to X \times X$ be a map. Then the group ${\rm Aut} \, (X, \, R)$ acts on $\Comp (R)$ by $(X, \, +) \mapsto (X, \, +^\varphi)$, and $(X, \, +) \mapsto B_+$ induces a bijection between the set of orbits $\Comp (R) / {\rm Aut} \, (X, \, R)$ and the set of isomorphism classes of skew left braces $B$ such that $(B, \, R_B) \cong (X, \, R)$.
\end{proposition}

\begin{proof}
Let $\varphi \in {\rm Aut} \, (X, \, R)$ and $(X, \, +) \in \Comp (R)$. Then $\varphi_* (B_+)$ is a skew left brace on $X$ with additive group $(X, \, +^\varphi)$, and $R_{\varphi_* (B_+)} = (\varphi \times \varphi) \, R \, (\varphi \times \varphi)^{-1} = R$, by \equref{transport}. By \thref{recognition}(2), $(X, \, +^\varphi) \in \Comp (R)$ and $B_{+^\varphi} = \varphi_* (B_+) \cong B_+$. Hence the action is well defined and the map induced on the orbits is well defined.

It is surjective: if $B$ is a skew left brace and $\theta \colon (B, \, R_B) \to (X, \, R)$ is an isomorphism, then $\theta_* (B)$ is a skew left brace on $X$ with $R_{\theta_* (B)} = R$, so $B \cong \theta_* (B) = B_+$ for some $(X, \, +) \in \Comp (R)$, by \thref{recognition}. It is injective: if $\psi \colon B_+ \to B_{+'}$ is an isomorphism of skew left braces, with $(X, \, +)$, $(X, \, +') \in \Comp (R)$, then $\psi$ is an isomorphism $(X, \, R_{B_+}) \to (X, \, R_{B_{+'}})$, i.e. $\psi \in {\rm Aut} \, (X, \, R)$, and $+' = +^\psi$.
\end{proof}

The second answer to our problem will be formulated in terms of the adjunction given by \equref{adjSLBa}.

\begin{theorem}\thlabel{exact}
Let $(X, \, R)$ be a solution of the braid equation, $\mathcal{B} := \mathcal{B} (X, \, R)$ and $\eta \colon X \to \mathcal{B}$ the unit of the adjoint pair of functors $ \mathcal{B} \dashv \mathcal{S}$ given by \equref{adjSLBa}. The following statements are equivalent:
\begin{enumerate}[(1)]
\item $(X, \, R)$ arises from a skew left brace;
\item there exists an ideal $I$ of $\mathcal{B}$ such that the composition $q \, \eta \colon X \to \mathcal{B}/I$ is bijective, where $q \colon \mathcal{B} \to \mathcal{B}/I$ is the canonical projection;
\item $\eta$ is injective and $\eta (X)$ is a complete set of representatives for the cosets of some ideal of $\mathcal{B}$.
\end{enumerate}
\end{theorem}

\begin{proof}
$(2) \Rightarrow (1)$. The projection $q$ is a morphism of skew left braces, hence a morphism of solutions $(\mathcal{B}, \, R_{\mathcal{B}}) \to (\mathcal{B}/I, \, R_{\mathcal{B}/I})$, by the functoriality of \equref{functorSa}. Therefore the bijection $q \, \eta$ satisfies $(q \, \eta \times q \, \eta) R = R_{\mathcal{B}/I} \, (q \, \eta \times q \, \eta)$, i.e. $(X, \, R)$ arises from the skew left brace $\mathcal{B}/I$.

$(1) \Rightarrow (2)$. Let $\theta \colon (X, \, R) \to (Y, \, R_{B'})$ be an isomorphism of solutions, where $B'$ is a skew left brace with underlying set $Y$. By the universal property of $\eta$ there is a unique morphism of skew left braces $u \colon \mathcal{B} \to B'$ such that $u \, \eta = \theta$. Since $\theta$ is surjective, so is $u$; let $I := u^{-1} (0)$, an ideal of $\mathcal{B}$. By the first isomorphism theorem \cite[Chapter II, Theorem 6.12]{buris}, $u$ induces an isomorphism of skew left braces $\overline{u} \colon \mathcal{B}/I \to B'$ with $\overline{u} \, q = u$, whence $\overline{u} \, (q \, \eta) = u \, \eta = \theta$. As $\theta$ and $\overline{u}$ are bijective, so is $q \, \eta$.

$(2) \Leftrightarrow (3)$. The map $q \, \eta$ is bijective if and only if $\eta$ is injective and $\eta (X)$ meets every coset of $I$ exactly once. By \cite[Lemma 2.3]{vendramin1}, the cosets modulo an ideal do not depend on which of the two group operations is used, so the statement is unambiguous.
\end{proof}

\begin{remark}\relabel{exact}
\thref{exact} gives a second answer, but it is of limited practical use: it requires knowledge of $\mathcal{B} (X, \, R)$, which is always infinite if $X \neq \emptyset$ (\prref{infinit}). In \thref{recognition}, the infinite skew left brace $\mathcal{B} (X, \, R)$ is replaced by a search on the set $X$ itself.
\end{remark}

\subsection{Applications}\selabel{applications}

For several classes of solutions \thref{recognition} takes a more explicit form. We begin with two special cases: involutive maps, and maps with $l_x = \Id_X$, for all $x \in X$.

\begin{proposition}\prlabel{involutive}
Let $R \colon X \times X \to X \times X$ be a left non-degenerate map.
\begin{enumerate}[(1)]
\item If $R$ is involutive, then $\Comp (R)$ is the set of all abelian group structures $(X, \, +)$ on $X$ which satisfy \equref{C1} and \equref{C2}. In particular, every skew left brace whose solution is isomorphic to $(X, \, R)$ is a brace.
\item If $l_x = \Id_X$ for all $x \in X$, then $\Comp (R)$ is the set of all group structures $(X, \, +)$ on $X$ such that $r_y (x) = - y + x + y$, for all $x$, $y \in X$, and the corresponding skew left braces are trivial.
\end{enumerate}
\end{proposition}

\begin{proof}
(1) By \leref{derived}(1), the derived operation of $R$ is $x \dl y = x$. Hence, for a group structure satisfying \equref{C1}, condition \equref{C3} is equivalent to $- y + x + y = x$ for all $x$, $y \in X$, by \rerefs{recognition}(1). The last statement follows from \prref{fibres}.

(2) For any group structure on $X$, \equref{C1} and \equref{C2} hold trivially, \equref{C3} reads $r_y (x) = - y + x + y$, and $x \circ_+ y = x + y$.
\end{proof}

Part (2) shows that the problem contains, as a special case, the problem of deciding whether a given rack is the conjugation rack of a group structure on the same set.

\begin{example}\exlabel{flip}
For the flip map $R = \tau_X$ both parts of \prref{involutive} apply: $\Comp (\tau_X)$ is the set of all abelian group structures on $X$. Since ${\rm Aut} \, (X, \, \tau_X) = \Sym{X}$, \prref{fibres} shows that the skew left braces whose solution is isomorphic to $(X, \, \tau_X)$ are, up to isomorphism, the trivial braces of the abelian groups of cardinality $|X|$. For instance, if $|X| = 8$, the flip map arises from three non-isomorphic braces.
\end{example}

\begin{example}\exlabel{D4Q8}
Let $G$ be a group. The solution of a trivial skew left brace $(G, \, \cdot, \, \cdot)$ is $R (x, \, y) = (y, \, y^{-1} x y)$; hence it depends only on the conjugation rack of the group $G$. For instance, let $D_4 = \langle r, \, s \mid r^4 = s^2 = 1, \, s r s = r^{-1} \rangle$ be the dihedral group of order $8$ and $Q_8 = \{ \pm 1, \, \pm i, \, \pm j, \, \pm k \}$ the quaternion group, and let $\varphi \colon D_4 \to Q_8$ be the bijection
\begin{gather*}
\varphi (1) = 1, \quad \varphi (r) = i, \quad \varphi (s) = j, \quad \varphi (r s) = k,\\
\varphi (r^2) = -1, \quad \varphi (r^3) = -i, \quad \varphi (r^2 s) = -j, \quad \varphi (r^3 s) = -k .
\end{gather*}
Let $G \in \{ D_4, \, Q_8 \}$. The centre of $G$ is $Z = \{1, \, z\}$, where $z = r^2$ if $G = D_4$ and $z = -1$ if $G = Q_8$; two elements $x$, $y \in G$ commute if and only if their images in $G/Z$ are equal or one of them is trivial, and $y^{-1} x y = x z$ otherwise. Since $\varphi (x r^2) = - \varphi (x)$, for all $x \in D_4$, the map $\varphi$ sends the centre of $D_4$ onto the centre of $Q_8$ and induces a bijection between the quotients by the centres; hence $\varphi (y^{-1} x y) = \varphi (y)^{-1} \varphi (x) \varphi (y)$, for all $x$, $y \in D_4$.

Thus $\varphi$ is an isomorphism between the solutions of the trivial skew left braces of $D_4$ and $Q_8$, although these skew left braces are not isomorphic, their additive groups being non-isomorphic.
\end{example}

\begin{corollary}\colabel{prime}
Let $X$ be a set with $p$ elements, where $p$ is a prime number. Then a map $R \colon X \times X \to X \times X$ arises from a skew left brace if and only if $R = \tau_X$.
\end{corollary}

\begin{proof}
The flip map arises from a skew left brace by \exref{flip}. Conversely, let $(X, \, +) \in \Comp (R)$. Then $(X, \, +)$ is a cyclic group of order $p$ and $\Aut (X, \, +)$ has order $p - 1$. By \thref{recognition} and \leref{identities}(2), $x \mapsto l_x$ is a morphism of groups from $(X, \, \circ_+)$, a group of order $p$, to $\Aut (X, \, +)$; hence $l_x = \Id_X$, for all $x \in X$. Now \equref{C3} gives $r_y (x) = x$, for all $x$, $y \in X$, i.e. $R = \tau_X$.
\end{proof}

The next case is $|X| = p^2$. Every group of order $p^2$ is abelian, so every skew left brace of order $p^2$ is a brace, and by \cite[Proposition 2.4]{Bach15} there are exactly four of them, up to isomorphism: the trivial braces of $\bZ_{p^2}$ and of $\bZ_p \times \bZ_p$, and the two braces of the next proposition. Up to isomorphism, only two solutions are obtained.

\begin{proposition}\prlabel{psquare}
Let $p$ be a prime number, and consider
\begin{align*}
B_1 &:= (\bZ_{p^2}, \, +, \, \circ_1), & x \circ_1 y &:= x + y + p x y,\\
B_2 &:= (\bZ_p \times \bZ_p, \, +, \, \circ_2), & (a, \, b) \circ_2 (c, \, d) &:= (a + c + bd, \, b + d).
\end{align*}
Then $B_1$ and $B_2$ are non-isomorphic braces with isomorphic solutions. Consequently, on a set with $p^2$ elements there are exactly two isomorphism classes of solutions arising from skew left braces: the flip map and $R_{B_1}$.
\end{proposition}

\begin{proof}
For $x \in \bZ_{p^2}$ let $l_x (y) := (1 + px) y$. Since $(1 + px)(1 - px) = 1$ in the ring $\bZ_{p^2}$, $l_x$ is an automorphism of $(\bZ_{p^2}, \, +)$, and $x + l_x (y) = x \circ_1 y$. Moreover,
\[
l_{x + l_x (y)} (z) = \bigl( 1 + p (x + y + pxy) \bigr) z = (1 + px + py) z = (1 + px)(1 + py) z = l_x l_y (z).
\]
Thus \equref{C1} and \equref{C2} hold, and $B_1$ is a brace whose solution has the first components $l_x$, by the proof of \thref{recognition}(1), in which \equref{C3} is not used. Similarly, for $(a, \, b) \in \bZ_p \times \bZ_p$ let $l_{(a, b)} (c, \, d) := (c + bd, \, d)$. This is an automorphism of $(\bZ_p \times \bZ_p, \, +)$, we have $(a, \, b) + l_{(a, b)} (c, \, d) = (a, \, b) \circ_2 (c, \, d)$, and
\[
l_{(a + c + bd, \, b + d)} (u, \, v) = \bigl( u + (b + d) v, \, v \bigr) = l_{(a, b)} \, l_{(c, d)} (u, \, v).
\]
Hence $B_2$ is a brace whose solution has the first components $l_{(a, b)}$. The two braces are not isomorphic, since their additive groups are not.

Both additive groups being abelian, \equref{C3} shows that in both solutions $r_y (x) = l^{-1}_{l_x (y)} (x)$. Consequently, a bijection $\psi \colon \bZ_{p^2} \to \bZ_p \times \bZ_p$ such that $\psi \, l_x = l_{\psi (x)} \, \psi$ for all $x$ also satisfies
\[
\psi \, r_y (x) = \psi \, l^{-1}_{l_x (y)} (x) = l^{-1}_{\psi (l_x (y))} \, \psi (x) = l^{-1}_{l_{\psi (x)} (\psi (y))} \, \psi (x) = r_{\psi (y)} \bigl( \psi (x) \bigr),
\]
so it is an isomorphism of solutions, by \equref{morcomp}. Every $x \in \bZ_{p^2}$ can be written uniquely as $x = x_0 + p x_1$, with $x_0$, $x_1 \in \{0, \, 1, \ldots, p - 1\}$, and we define $\psi (x_0 + p x_1) := (x_1, \, x_0)$, where on the right-hand side $x_0$ and $x_1$ are read modulo $p$. For $x = x_0 + p x_1$ and $y = y_0 + p y_1$ we have $pxy = p x_0 y_0$ in $\bZ_{p^2}$, and hence
\[
\psi \bigl( l_x (y) \bigr) = \psi \bigl( y_0 + p \, (y_1 + x_0 y_0) \bigr) = (y_1 + x_0 y_0, \, y_0) = l_{(x_1, x_0)} (y_1, \, y_0) = l_{\psi (x)} \bigl( \psi (y) \bigr).
\]
Thus $\psi$ is an isomorphism $(B_1, \, R_{B_1}) \to (B_2, \, R_{B_2})$.

Finally, the two trivial braces of order $p^2$ have the flip map as solution, while $R_{B_1}$ is not the flip map, since $l_1$ is multiplication by $1 + p \neq 1$. Together with \cite[Proposition 2.4]{Bach15}, this proves the last statement.
\end{proof}

\begin{remark}\relabel{pcube}
The case $|X| = p^3$ is considerably more complicated: there are five groups of order $p^3$, two of them non-abelian, so that, unlike in \prref{psquare}, the compatible group structures need not be abelian. For this case, see the recent preprint of A. Saki \cite{Saki}.
\end{remark}

The small orders considered above are not exceptional: asymptotically, almost no solution arises from a skew left brace.

\begin{proposition}\prlabel{asymptotic}
For a positive integer $n$, let $b_n$, $d_n$ and $i_n$ be the numbers of isomorphism classes of solutions of the braid equation on a set with $n$ elements which arise from skew left braces, which are non-degenerate, and which are involutive and non-degenerate, respectively. Then
\[
\lim_{n \to \infty} \frac{b_n}{i_n} = 0 \qquad \text{and, in particular,} \qquad \lim_{n \to \infty} \frac{b_n}{d_n} = 0.
\]
\end{proposition}

\begin{proof}
By counting pairs of group laws on a fixed set of $n$ elements, we shall show that $\log_2 b_n = o(n^2)$. A construction using disjoint transpositions will give a quadratic lower bound for $\log_2 i_n$.

Let $X$ be a set with $n$ elements and $k := \lfloor \log_2 n \rfloor$. A group structure on $X$ is determined by its neutral element $e$ and by the subgroup of $\Sym{X}$ consisting of its left translations, since the left translation by $x$ is the unique element of this subgroup which maps $e$ to $x$. A group of order $n$ is generated by at most $k$ elements, since every proper enlargement of a subgroup at least doubles its order. Hence there are at most $n \, (n!)^k$ group structures on $X$, and at most $n^2 \, (n!)^{2k}$ skew left brace structures on $X$. By the discussion following \deref{arise}, every solution on $X$ which arises from a skew left brace is of the form $R_B$, for a skew left brace $B$ on the set $X$; thus $b_n \leq n^2 \, (n!)^{2k}$, and therefore $\log_2 b_n = O \bigl( n (\log n)^2 \bigr)$.

Since $i_n \leq d_n$, it suffices to bound $i_n$ from below. We adapt Blackburn's construction of kei \cite[proof of Theorem~11]{Blackburn}. Put $m := \lfloor n/2 \rfloor$ and choose $m$ disjoint pairs $P_1, \ldots, P_m$ in $X$. The corresponding transpositions generate a subgroup $V \cong \bZ_2^m$ of $\Sym{X}$. For each $j$ choose $L_j \in V$ independently and put $l_x := L_j$ for $x \in P_j$. If $n$ is odd, put $l_x := \Id_X$ for the remaining point.

The map $R (x, \, y) := \bigl( l_x (y), \, l_y (x) \bigr)$ is non-degenerate. Each $l_x$ preserves every $P_j$, so $l_{l_x (y)} = l_y$ for all $x$, $y \in X$. Since $l_x^2 = \Id_X$ for all $x \in X$, we obtain
\[
R^2 (x, \, y) = \bigl( l_{l_x (y)} \, l_y (x), \, l_{l_y (x)} \, l_x (y) \bigr) = \bigl( l_y^2 (x), \, l_x^2 (y) \bigr) = (x, \, y).
\]
Moreover, \equref{B1} reduces to $l_x l_y = l_y l_x$, which holds since $V$ is abelian. Hence $R$ is a solution by \leref{derived}(2).

The $2^{m^2}$ choices give distinct maps $R$, since $L_j = l_x$ for $x \in P_j$; at most $n!$ of them belong to any one isomorphism class. Hence
\[
\log_2 i_n \geq m^2 - \log_2 (n!) \geq (n - 1)^2/4 - n \log_2 n.
\]
Together with the upper bound for $\log_2 b_n$, this proves the assertion.
\end{proof}

\subsection{Lyubashenko's solutions}\selabel{lyubashenko}

The best known solutions are due to Lyubashenko. For two permutations $f$, $g \colon X \to X$ let
\begin{equation}\eqlabel{lyub}
R_{f, g} \colon X \times X \to X \times X, \qquad R_{f, g} (x, \, y) := \bigl( f(y), \, g(x) \bigr),
\end{equation}
i.e. $l_x = f$ and $r_y = g$, for all $x$, $y \in X$. Then $R_{f, g}$ is a solution of the braid equation if and only if $fg = gf$. In this case $R_{f, g}$ is bijective and non-degenerate. The flip map
$\tau_X = R_{\Id_X, \Id_X}$ is the only one which arises from a skew left brace:

\begin{corollary}\colabel{lyub}
Let $f$, $g$ be commuting permutations of a non-empty set $X$. Then the Lyubashenko solution $(X, \, R_{f, g})$ arises from a skew left brace if and only if $f = g = \Id_X$, i.e. $R_{f, g} = \tau_X$.\footnote{For $g \neq f^{-1}$, \coref{lyub} was already observed in \cite[Example 3.5]{JP}.}
\end{corollary}

\begin{proof}
By \exref{compex}(1) and (3), $\Comp (R_{f, g}) \neq \emptyset$ if and only if $f = g = \Id_X$, since every non-empty set admits an abelian group structure. Now apply \thref{recognition}.
\end{proof}

Solutions of this kind are sometimes regarded as uninteresting. In our opinion no solution is bad in itself: what may be inadequate are the methods chosen to study it. A pleasant surprise is that the Lyubashenko solutions have, in fact, already been counted in combinatorics, under a different name and for entirely different reasons: their number is the number of conjugacy classes of pairs of commuting permutations, whose generating function follows from an identity of Britnell \cite{Britnell}. We explain this in detail.

\begin{remark}\relabel{lyubclass}
Let $(X, \, R_{f, g})$ and $(X', \, R_{f', g'})$ be Lyubashenko solutions. By \equref{morcomp}, they are isomorphic if and only if there exists a bijection $\psi \colon X \to X'$ such that $f' = \psi f \psi^{-1}$ and
$g' = \psi g \psi^{-1}$.

Now, a pair $(f, \, g)$ of commuting permutations of $X$ is the same thing as an action of the group $\bZ \times \bZ$ on $X$, namely $(a, \, b) \cdot x := f^a g^b (x)$. Thus two Lyubashenko solutions are isomorphic if and only if the corresponding $\bZ \times \bZ$-sets are isomorphic, and the isomorphism classes of Lyubashenko solutions on $X$ are the orbits of the action of $\Sym{X}$ by simultaneous conjugation on the set of pairs of commuting permutations of $X$.

Let $a_n$ be the number of isomorphism classes of Lyubashenko solutions on a set with $n$ elements, and $T(n)$ the number of ordered triples of pairwise commuting elements of $\Sym{X}$, where $|X| = n$. Then \cite{oeis}
\[
a_n = \frac{T(n)}{n!}.
\]
Indeed, by the Cauchy--Frobenius lemma (often called Burnside's lemma) \cite[Theorem 3.22]{Rotman}, $a_n = \frac{1}{n!} \sum_{h \in \Sym{X}} c(h)$, where $c(h)$ is the number of pairs of commuting permutations which also commute with $h$, and $\sum_{h \in \Sym{X}} c(h) = T(n)$. Using a formal identity proved by Britnell
\cite[equation (1)]{Britnell} we obtain
\begin{equation}\eqlabel{genfun}
1 + \sum_{n \geq 1} a_n t^n = \prod_{d \geq 1} \bigl( 1 - t^d \bigr)^{- \sigma_1 (d)}, \qquad \text{where} \quad \sigma_1 (d) := \sum_{e \mid d} e.
\end{equation}

Recall that, if $d = p_1^{k_1} \cdots p_r^{k_r}$ is the decomposition of $d$ into prime factors, then
\[
\sigma_1 (d) = \prod_{i = 1}^{r} \bigl( 1 + p_i + \cdots + p_i^{k_i} \bigr) = \prod_{i = 1}^{r} \frac{p_i^{k_i + 1} - 1}{p_i - 1}.
\]

In particular, $a_1, \ldots, a_{10}$ are equal to $1$, $4$, $8$, $21$, $39$, $92$, $170$, $360$, $667$, $1316$: this is the sequence A061256 of \cite{oeis}. By \coref{lyub}, for every $n\geq 1$, exactly $a_n - 1$ of the isomorphism classes of Lyubashenko solutions on a set with $n$ elements do not arise from skew left braces. For instance, on a set with $4$ elements there are $20$ of them, while only $2$ isomorphism classes of solutions arise from skew left braces (Table~\ref{tab:count}).

This illustrates once again the huge gap between the solutions covered by skew left braces and the non-degenerate solutions:
for $2 \leq n \leq 7$, the Lyubashenko solutions alone, which are the simplest non-degenerate solutions, are far more numerous than all the solutions arising from skew left braces.
\end{remark}

The most natural Lyubashenko solutions are given by translations in abelian groups. In spite of their algebraic origin, they do not arise from skew left braces either, except in the trivial case.

\begin{corollary}\colabel{transl}
Let $(G, \, +)$ be an abelian group and $g_1$, $g_2 \in G$. Then
\begin{equation}\eqlabel{transl}
R_{(G, g_1, g_2)} \colon G \times G \to G \times G, \qquad R_{(G, g_1, g_2)} (x, \, y) := (y + g_1, \, x + g_2),
\end{equation}
is a bijective non-degenerate solution of the braid equation, which arises from a skew left brace if and only if $g_1 = g_2 = 0$.
\end{corollary}

\begin{proof}
For $g \in G$ let $t_g \colon G \to G$, $t_g (x) := x + g$. Since $G$ is abelian, $t_{g_1}$ and $t_{g_2}$ are commuting permutations of $G$, and $R_{(G, g_1, g_2)} = R_{t_{g_1}, t_{g_2}}$. The conclusion follows from \coref{lyub}, since $t_g = \Id_G$ if and only if $g = 0$.
\end{proof}

For the solutions \equref{transl}, the isomorphism class is determined by the subgroup of relations between $g_1$ and $g_2$ and by the index of the subgroup $H := \langle g_1, \, g_2 \rangle$ that they generate. Let
\begin{equation}\eqlabel{relations}
\Delta := \{ (a, \, b) \in \bZ \times \bZ \mid a g_1 + b g_2 = 0 \}
\end{equation}
be the subgroup of relations between $g_1$ and $g_2$.

\begin{proposition}\prlabel{translclass}
Let $(G, \, +)$, $(G', \, +)$ be abelian groups, $g_1$, $g_2 \in G$, $g'_1$, $g'_2 \in G'$, and let $H$, $\Delta$, respectively $H'$, $\Delta'$, be the corresponding subgroups. The following statements are equivalent:
\begin{enumerate}[(1)]
\item $(G, \, R_{(G, g_1, g_2)}) \cong (G', \, R_{(G', g'_1, g'_2)})$;
\item $\Delta = \Delta'$ and $[G : H] = [G' : H']$ as cardinals;
\item $[G : H] = [G' : H']$ and there exists an isomorphism of groups $\varphi \colon H \to H'$ such that $\varphi (g_1) = g'_1$ and $\varphi (g_2) = g'_2$.
\end{enumerate}
\end{proposition}

\begin{proof}
$(1) \Leftrightarrow (2)$. The action of $\bZ \times \bZ$ on $G$ associated with $t_{g_1}$ and $t_{g_2}$ is $(a, \, b) \cdot x = x + a g_1 + b g_2$. Its orbits are the cosets of $H$, and all the points have the stabilizer $\Delta$. Thus $G$ is the disjoint union of $[G : H]$ orbits, all of them isomorphic to the $\bZ \times \bZ$-set $(\bZ \times \bZ)/\Delta$, and similarly for $G'$. By \reref{lyubclass}, (1) holds if and only if the $\bZ \times \bZ$-sets $G$ and $G'$ are isomorphic. An isomorphism of $\bZ \times \bZ$-sets maps orbits bijectively onto orbits and preserves stabilizers; hence (1) implies (2). Conversely, if (2) holds, then $G$ and $G'$ are disjoint unions of the same number of copies of $(\bZ \times \bZ)/\Delta$, hence they are isomorphic $\bZ \times \bZ$-sets.

$(2) \Leftrightarrow (3)$. Consider the surjective morphism of groups $\pi \colon \bZ \times \bZ \to H$, $\pi (a, \, b) := a g_1 + b g_2$, whose kernel is $\Delta$, and the isomorphism $\ol{\pi} \colon (\bZ \times \bZ)/\Delta \to H$ induced by it. If $\Delta = \Delta'$, then $\varphi := \ol{\pi'} \, \ol{\pi}^{\, -1} \colon H \to H'$ is an isomorphism with $\varphi (g_i) = g'_i$, for $i = 1$, $2$. Conversely, if such a $\varphi$ exists, then $a g_1 + b g_2 = 0$ if and only if $a g'_1 + b g'_2 = \varphi (a g_1 + b g_2) = 0$, i.e. $\Delta = \Delta'$.
\end{proof}

Using again the sum of divisors function $\sigma_1 (d) = \sum_{e \mid d} e$, we obtain:

\begin{corollary}\colabel{translcount}
Let $n$ be a positive integer. The number of isomorphism classes of solutions $R_{(G, g_1, g_2)}$, where $G$ ranges over the abelian groups of order $n$ and $(0, \, 0) \neq (g_1, \, g_2) \in G\times G$, is equal to
\begin{equation}\eqlabel{transcount}
\sum_{d \mid n} \sigma_1 (d) \, - \, 1 \, = \, \sum_{d \mid n} \bigl( \sum_{e \mid d} e \bigr) \, - \, 1  ,
\end{equation}
and none of these solutions arises from a skew left brace.
\end{corollary}

\begin{proof}
Let $|G| = n$. Then $\Delta$ is a subgroup of $\bZ \times \bZ$ of index $d := |H|$, which divides $n$, and $\Delta \neq \bZ \times \bZ$, since $(g_1, \, g_2) \neq (0, \, 0)$. As $[G : H] = n/d$, the isomorphism class of $R_{(G, g_1, g_2)}$ is determined by $\Delta$, by \prref{translclass}, and different subgroups $\Delta$ give non-isomorphic solutions. Conversely, every subgroup $\Delta \neq \bZ \times \bZ$ whose index $d$ divides $n$ is obtained in this way: take $G := (\bZ \times \bZ)/\Delta \times \bZ_{n/d}$, $g_1 := \bigl( \ol{(1, \, 0)}, \, 0 \bigr)$ and $g_2 := \bigl( \ol{(0, \, 1)}, \, 0 \bigr)$. Hence the isomorphism classes are in bijection with the subgroups $\Delta \neq \bZ \times \bZ$ of $\bZ \times \bZ$ whose index divides $n$, and \equref{transcount} follows, since $\bZ \times \bZ$ has exactly $\sigma_1 (d)$ subgroups of index $d$. The last statement is \coref{transl}.
\end{proof}

\begin{remarks}\relabel{lyub}
(1) By \prref{translclass}, $R_{(\bZ_4, 2, 0)} \cong R_{(\bZ_2 \times \bZ_2, (1, 0), (0, 0))}$, since in both cases $\Delta = 2 \bZ \times \bZ$ and the index is $2$, although the isomorphism is not a morphism of groups. On the other hand, interchanging $g_1$ and $g_2$ may change the isomorphism class: $R_{(\bZ_2, 1, 0)} \not\cong R_{(\bZ_2, 0, 1)}$, since the corresponding subgroups of relations are $2 \bZ \times \bZ$ and $\bZ \times 2 \bZ$.

(2) For $n = 2, 3, \ldots, 8$ the number \equref{transcount} is equal to $3$, $4$, $10$, $6$, $19$, $8$, $25$. The function $n \mapsto \sum_{d \mid n} \sigma_1 (d)$ is multiplicative, and $\sum_{k = 0}^{m} \sigma_1 (p^k) = \sum_{j = 0}^{m} (m + 1 - j) \, p^j$ for a prime number $p$. For instance, there are $p + 1$ isomorphism classes of solutions \equref{transl} with $(g_1, \, g_2) \neq (0, \, 0)$ on a set with $p$ elements, and $(p + 2)(q + 2) - 1$ on a set with $pq$ elements, if $p \neq q$ are prime numbers.
\end{remarks}

The automorphism group of the solution \equref{transl} can also be described explicitly. Recall that if $K$ is a group and $I$ a set, the wreath product $K \wr \Sym{I}$ is the semidirect product $K^I \rtimes \Sym{I}$, where $\Sym{I}$ acts on $K^I$ by permuting the coordinates.

\begin{corollary}\colabel{translaut}
Let $(G, \, +)$ be an abelian group, $g_1$, $g_2 \in G$ and $H := \langle g_1, \, g_2 \rangle$. Then
\[
{\rm Aut} \, \bigl( G, \, R_{(G, g_1, g_2)} \bigr) = \{ \psi \in \Sym{G} \mid \psi (x + h) = \psi (x) + h, \,\, \text{for all} \,\, x \in G, \, h \in H \} \cong H \wr \Sym{G/H}.
\]
In particular, if $G$ is finite, $|G| = n$ and $|H| = d$, then $\bigl| {\rm Aut} \, \bigl( G, \, R_{(G, g_1, g_2)} \bigr) \bigr| = d^{\, n/d} \, (n/d)!$.
\end{corollary}

\begin{proof}
By \equref{morcomp}, a permutation $\psi$ of $G$ is an automorphism of $R_{t_{g_1}, t_{g_2}}$ if and only if $\psi$ commutes with $t_{g_1}$ and $t_{g_2}$, i.e. with all the translations $t_h$, $h \in H$, since $t_{a g_1 + b g_2} = t_{g_1}^a t_{g_2}^b$. Such a $\psi$ maps every coset of $H$ onto a coset of $H$, so it induces a permutation $\sigma$ of $G/H$. Fix a set $\{ c_i \mid i \in G/H \}$ of representatives, $c_i \in i$, and write $\psi (c_i) = c_{\sigma (i)} + h_i$, with $h_i \in H$; then $\psi (c_i + h) = c_{\sigma (i)} + h_i + h$, for all $h \in H$. Thus $\psi$ is determined by the pair $\bigl( (h_i)_{i \in G/H}, \, \sigma \bigr)$, and conversely every pair $\bigl( (h_i)_i, \, \sigma \bigr) \in H^{G/H} \times \Sym{G/H}$ defines in this way a permutation of $G$ which commutes with all $t_h$, $h \in H$. If $\psi'$ corresponds to $\bigl( (h'_i)_i, \, \sigma' \bigr)$, then $\psi' \psi (c_i) = c_{\sigma' \sigma (i)} + h'_{\sigma (i)} + h_i$, so $\psi' \psi$ corresponds to $\bigl( (h'_{\sigma (i)} + h_i)_i, \, \sigma' \sigma \bigr)$. This is the multiplication of the wreath product $H \wr \Sym{G/H}$, and the last statement follows.
\end{proof}

For instance, the automorphism group of the flip map on $G$, i.e. $H = 0$, is $\Sym{G}$, while if $g_1$ and $g_2$ generate $G$, then the only automorphisms of $R_{(G, g_1, g_2)}$ are the translations of $G$.

\section{The retraction and irretractable solutions}\selabel{retraction}

In this section we show that a large part of our problem is decided by a condition which can be read off the map $R$, and we describe what remains to be decided. We first restate \thref{recognition} in terms of the multiplicative group; this is the form in which it will be applied.

\begin{proposition}\prlabel{multiplicative}
Let $R \colon X \times X \to X \times X$ be a non-degenerate map and $(X, \, \circ)$ a group structure on the set $X$. Then $(X, \, \circ)$ is the multiplicative group of a skew left brace $B$ on $X$ with $R_B = R$ if and only if for all $x$, $y$, $z\in X$:
\begin{align}
& l_{x \circ y} = l_x l_y, \tag{M1}\label{eq:M1}\\
& x \circ y = l_x (y) \circ r_y (x), \tag{M2}\label{eq:M2}\\
& l_x (y \circ z) = l_x (y) \circ l_{r_y (x)} (z). \tag{M3}\label{eq:M3}
\end{align}
In this case $B$ is unique, and its addition is given by $x + y = x \circ l_x^{-1} (y)$.
\end{proposition}

\begin{proof}
If $B = (X, \, +, \, \circ)$ is a skew left brace with $R_B = R$, then \equref{M1}, \equref{M2} and \equref{M3} are \leref{identities}(2), (3) and (4), and $x + y = x \circ l_x^{-1} (y)$ by \leref{identities}(1); in particular, $B$ is determined by $R$ and $\circ$.

Conversely, assume that \equref{M1}--\equref{M3} hold, and let $e$ be the neutral element of $(X, \, \circ)$. Applying the map $z \mapsto l_z$ to both sides of \equref{M2} and using \equref{M1}, we obtain $l_x l_y = l_{x \circ y} = l_{l_x (y) \circ r_y (x)} = l_{l_x (y)} \, l_{r_y (x)}$, i.e. \equref{B1}, which we shall use in the form

\begin{equation}\eqlabel{B1bis}
l_{r_y (x)} = l^{-1}_{l_x (y)} \, l_x l_y, \qquad x, \, y \in X.
\end{equation}
By \equref{M1}, $l_e = l_e l_e$, so $l_e = \Id_X$. Taking $y = z = e$ in \equref{M3} we get $l_x (e) = l_x (e) \circ l_{r_e (x)} (e)$, i.e. $l_{r_e (x)} (e) = e$ for all $x\in X$; since $r_e$ is surjective, $l_z (e) = e$ for all $z \in X$.

Define $x + y := x \circ l_x^{-1} (y)$. Then $e + y = y$ and $x + e = x$. To prove that $+$ is associative, let $x$, $y$, $z\in X$ and $u := l_x^{-1} (y)$, so that $x + y = x \circ u$. By \equref{M1},
\[
(x + y) + z = x \circ u \circ l_u^{-1} l_x^{-1} (z), \qquad \text{while} \qquad x + (y + z) = x \circ l_x^{-1} \bigl( y \circ l_y^{-1} (z) \bigr).
\]
Thus we have to show that $l_x \bigl( u \circ l_u^{-1} l_x^{-1} (z) \bigr) = y \circ l_y^{-1} (z)$. By \equref{M3}, the left-hand side is equal to $l_x (u) \circ l_{r_u (x)} \, l_u^{-1} l_x^{-1} (z)$, and the conclusion follows, since $l_x (u) = y$ and $l_{r_u (x)} = l_y^{-1} l_x l_u$ by \equref{B1bis}. Moreover, $x + l_x (\overline{x}) = x \circ \overline{x} = e$, so every element has a right inverse; hence $(X, \, +)$ is a group with neutral element $e$. By construction, $x + l_x (y) = x \circ y$, i.e. $\circ = \circ_+$.

It remains to show that $(X, \, +)$ is $R$-compatible; then $B := B_+$ is the required skew left brace, by \thref{recognition}. Condition \equref{C2} is \equref{M1}. For \equref{C1} we use \equref{M3} and \equref{B1bis}:
\[
l_x (y + z) = l_x \bigl( y \circ l_y^{-1} (z) \bigr) = l_x (y) \circ l_{r_y (x)} l_y^{-1} (z) = l_x (y) \circ l^{-1}_{l_x (y)} \bigl( l_x (z) \bigr) = l_x (y) + l_x (z).
\]
Finally, with $c := l_x (y)$, \equref{M2} gives $x + c = x \circ y = c \circ r_y (x) = c + l_c \bigl( r_y (x) \bigr)$, which is \equref{C3}.
\end{proof}

Throughout the rest of this section, $R$ is a non-degenerate map, and we consider
\begin{equation}\eqlabel{Psi}
\Psi \colon X \to \Sym{X} \times \Sym{X}, \qquad \Psi (x) := \bigl( l_x, \, r_x^{-1} \bigr),
\end{equation}
together with the equivalence relation on $X$ defined by
\begin{equation}\eqlabel{sim}
x \sim y \quad \Longleftrightarrow \quad \Psi (x) = \Psi (y) \quad \Longleftrightarrow \quad l_x = l_y \,\, \text{and} \,\, r_x = r_y .
\end{equation}
The class of $x$ is denoted by $[x]$, and $\ol{X} := X/\!\sim$. This is the \emph{retraction relation} of $R$, introduced in \cite{etingof} for involutive solutions and in \cite{JPZ} for the general case.
We call $(X, \, R)$ \emph{irretractable} if $\Psi$ is injective. For a non-degenerate solution, the subgroup $\mathcal{G}(X, \, R)$ of $\Sym{X} \times \Sym{X}$ generated by $\Psi (X)$ is the permutation group of $(X, \, R)$ \cite{soloviev}. It has a natural structure of skew left brace, for which $\Psi \colon (X, \, R) \to \bigl( \mathcal{G}(X, \, R), \, R_{\mathcal{G}(X, \, R)} \bigr)$ is a morphism of solutions \cite[Section 2]{CT}. We are interested in the case where the set $\Psi (X)$ itself is a subgroup.

\begin{lemma}\lelabel{psi}
Let $R \colon X \times X \to X \times X$ be a non-degenerate map satisfying \equref{B1} and \equref{B3}, for instance a non-degenerate solution of the braid equation. Then, for all
$x$, $x'$, $y$, $y' \in X$:
\begin{enumerate}[(1)]
\item $\Psi (x) \, \Psi (y) = \Psi \bigl( l_x (y) \bigr) \, \Psi \bigl( r_y (x) \bigr)$;
\item if $x \sim x'$ and $y \sim y'$, then $l_x (y) \sim l_{x'} (y')$ and $r_y (x) \sim r_{y'} (x')$.
\end{enumerate}
\end{lemma}

\begin{proof}
(1) The equality of the first components is \equref{B1}. The second components are $r_x^{-1} r_y^{-1} = (r_y r_x)^{-1}$ and $r^{-1}_{l_x (y)} r^{-1}_{r_y (x)} = \bigl( r_{r_y (x)} r_{l_x (y)} \bigr)^{-1}$, and they are equal by \equref{B3}, written for $(x, \, y)$ instead of $(y, \, z)$.

(2) Assume first that $x = x'$. Since $y \sim y'$, we have $\Psi (y) = \Psi (y')$, in particular $r_y = r_{y'}$, so $r_y (x) = r_{y'} (x)$, and by (1),
\[
\Psi \bigl( l_x (y') \bigr) = \Psi (x) \, \Psi (y') \, \Psi \bigl( r_{y'} (x) \bigr)^{-1} = \Psi (x) \, \Psi (y) \, \Psi \bigl( r_y (x) \bigr)^{-1} = \Psi \bigl( l_x (y) \bigr).
\]
Assume now that $y = y'$. Since $x \sim x'$, we have $\Psi (x) = \Psi (x')$, in particular $l_x = l_{x'}$, so $l_x (y) = l_{x'} (y)$, and by (1),
\[
\Psi \bigl( r_y (x') \bigr) = \Psi \bigl( l_{x'} (y) \bigr)^{-1} \, \Psi (x') \, \Psi (y) = \Psi \bigl( l_x (y) \bigr)^{-1} \, \Psi (x) \, \Psi (y) = \Psi \bigl( r_y (x) \bigr).
\]
In general, the two cases give $l_x (y) \sim l_x (y') = l_{x'} (y')$ and $r_y (x) \sim r_y (x') = r_{y'} (x')$.
\end{proof}

Let $R$ be as in \leref{psi}. By \leref{psi}(2), the map
\[
\ol{R} \colon \ol{X} \times \ol{X} \to \ol{X} \times \ol{X}, \qquad \ol{R} \bigl( [x], \, [y] \bigr) := \bigl( [l_x (y)], \, [r_y (x)] \bigr)
\]
is well defined; following \cite[Section 3.2]{etingof}, where it was introduced for involutive solutions, we call $\Ret (X, \, R) := (\ol{X}, \, \ol{R})$ the \emph{retraction} of $(X, \, R)$. For arbitrary non-degenerate solutions see \cite[Definition 4.1]{JPZ}. Its components are $\ol{l}_{[x]} ([y]) = [l_x (y)]$ and $\ol{r}_{[y]} ([x]) = [r_y (x)]$, and the canonical projection $\pi \colon X \to \ol{X}$ satisfies
$(\pi \times \pi) R = \ol{R} (\pi \times \pi)$.

For the solution of a skew left brace, the relation $\sim$ is described by the socle.

\begin{proposition}\prlabel{socle}
Let $B = (X, \, +, \, \circ)$ be a skew left brace and $R = R_B$. Then $\Psi \colon (X, \, \circ) \to \Sym{X} \times \Sym{X}$ is a morphism of groups whose kernel is $\Soc (B)$. Consequently, $x \sim y$ if and only if $y \in x \circ \Soc (B) = x + \Soc (B)$.
\end{proposition}

\begin{proof}
This is \cite[Proposition 2.8]{Bach}.
\end{proof}

The main result of this section is the following.

\begin{theorem}\thlabel{retraction}
Let $R$ be a non-degenerate map satisfying \equref{B1} and \equref{B3}, for instance a non-degenerate solution of the braid equation, and assume that $\Psi (X)$ is a subgroup of $\Sym{X} \times \Sym{X}$. Then:
\begin{enumerate}[(1)]
\item There exists a unique group structure $\circ$ on $\ol{X}$ such that the bijection $\ol{\Psi} \colon \ol{X} \to \Psi (X)$, $\ol{\Psi} ([x]) := \Psi (x)$, is an isomorphism of groups. Explicitly, $[x] \circ [y] = [w]$ if and only if $l_w = l_x l_y$ and $r_w = r_y r_x$.
\item The operation $[x] + [y] := [x] \circ \ol{l}_{[x]}^{\, -1} ([y])$ is well defined, and $Q = Q(X, \, R) := (\ol{X}, \, +, \, \circ)$ is a skew left brace such that $R_Q = \ol{R}$. In particular, $\Ret (X, \, R)$ is a bijective non-degenerate solution of the braid equation which arises from a skew left brace.
\item If $R = R_B$ for a skew left brace $B$ on $X$, then the projection $\pi \colon B \to Q$ is a surjective morphism of skew left braces with kernel $\Soc (B)$; hence $Q \cong B/\Soc (B)$.
\end{enumerate}
\end{theorem}

\begin{proof}
(1) By \equref{sim}, $\ol{\Psi}$ is well defined and bijective, so the required group structure is the one transported from $\Psi (X)$. For this structure, $[x] \circ [y] = [w]$ if and only if $\Psi (w) = \Psi (x) \Psi (y)$, i.e. $l_w = l_x l_y$ and $r_w^{-1} = r_x^{-1} r_y^{-1}$.

(2) We apply \prref{multiplicative} to the map $\ol{R}$ and the group $(\ol{X}, \, \circ)$. Let $e \in X$ with $\Psi (e) = (\Id_X, \, \Id_X)$; then $[e]$ is the neutral element of $(\ol{X}, \, \circ)$, and $\ol{l}_{[e]} = \ol{r}_{[e]} = \Id_{\ol{X}}$.

Let $[x] \circ [y] = [w]$. By (1), for every $z \in X$ we have
\[
\ol{l}_{[w]} ([z]) = [l_w (z)] = [l_x l_y (z)] = \ol{l}_{[x]} \, \ol{l}_{[y]} ([z]), \qquad \ol{r}_{[w]} ([z]) = [r_w (z)] = [r_y r_x (z)] = \ol{r}_{[y]} \, \ol{r}_{[x]} ([z]).
\]
Thus \equref{M1} holds for $\ol{R}$ and $\ol{r}_{[x] \circ [y]} = \ol{r}_{[y]} \, \ol{r}_{[x]}$. Taking $[y]$ to be the inverse of $[x]$ in $(\ol{X}, \, \circ)$, we see that the maps $\ol{l}_{[x]}$ and $\ol{r}_{[x]}$ are bijective, i.e. $\ol{R}$ is non-degenerate; in particular, the operation $+$ is well defined.

Condition \equref{M2} for $\ol{R}$ reads $[x] \circ [y] = [l_x (y)] \circ [r_y (x)]$. Applying the isomorphism $\ol{\Psi}$, this is \leref{psi}(1).

For \equref{M3}, let $x$, $y$, $z \in X$, $[w] := [y] \circ [z]$ and $x' := r_y (x)$. We have to prove that $[l_x (w)] = [l_x (y)] \circ [l_{x'} (z)]$, i.e. that $\Psi \bigl( l_x (w) \bigr) = \Psi \bigl( l_x (y) \bigr) \, \Psi \bigl( l_{x'} (z) \bigr)$. Since $r_w = r_z r_y$, we have $r_w (x) = r_z (x')$. Using \leref{psi}(1) three times and $\Psi (w) = \Psi (y) \Psi (z)$, we obtain
\begin{align*}
\Psi \bigl( l_x (y) \bigr) \, \Psi \bigl( l_{x'} (z) \bigr) &= \Psi (x) \, \Psi (y) \, \Psi (x')^{-1} \, \Psi (x') \, \Psi (z) \, \Psi \bigl( r_z (x') \bigr)^{-1}\\
&= \Psi (x) \, \Psi (w) \, \Psi \bigl( r_w (x) \bigr)^{-1} = \Psi \bigl( l_x (w) \bigr).
\end{align*}
By \prref{multiplicative}, $Q = (\ol{X}, \, +, \, \circ)$ is a skew left brace with $R_Q = \ol{R}$. The last assertion follows from \cite[Theorem 3.1]{vendramin1}.

(3) Let $B = (X, \, +_B, \, \circ_B)$. By \prref{socle}, $\Psi$ is a morphism of groups defined on $(X, \, \circ_B)$. Since $\ol{\Psi} \pi = \Psi$ and $\ol{\Psi}$ is an isomorphism of groups, $\pi \colon (X, \, \circ_B) \to (\ol{X}, \, \circ)$ is a morphism of groups. By the definition of $\ol{R}$, $\pi \, l_x = \ol{l}_{\pi (x)} \, \pi$, hence also $\pi \, l_x^{-1} = \ol{l}_{\pi (x)}^{\, -1} \, \pi$. Since $x +_B y = x \circ_B l_x^{-1} (y)$ by \leref{identities}(1), we obtain
\[
\pi (x +_B y) = \pi (x) \circ \pi \bigl( l_x^{-1} (y) \bigr) = \pi (x) \circ \ol{l}_{\pi (x)}^{\, -1} \bigl( \pi (y) \bigr) = \pi (x) + \pi (y).
\]
Thus $\pi$ is a surjective morphism of skew left braces. Its kernel is the class of $0$, which is $\Soc (B)$ by \prref{socle}, and therefore $Q \cong B/\Soc (B)$.
\end{proof}

\begin{remarks}\relabel{CT}
(1) Let $(X, \, R)$ be a non-degenerate solution. Since $\Psi \colon (X, \, R) \to \bigl( \mathcal{G}(X, \, R), \, R_{\mathcal{G}(X, \, R)} \bigr)$ is a morphism of solutions \cite[Section 2]{CT} whose fibres are the classes of $\sim$, the set $\Psi (X)$ is a sub-solution of $\bigl( \mathcal{G}(X, \, R), \, R_{\mathcal{G}(X, \, R)} \bigr)$, and $\ol{\Psi} \colon \Ret (X, \, R) \to \Psi (X)$ is an isomorphism of solutions. If $\Psi (X)$ is a subgroup, then $\Psi (X) = \mathcal{G}(X, \, R)$; hence $\Ret (X, \, R)$ is isomorphic to the solution of the skew left brace $\mathcal{G}(X, \, R)$. Thus, for solutions, the existence of a skew left brace in \thref{retraction}(2) can also be derived from \cite{CT}.

(2) The identity \equref{B2} is not used in \thref{retraction}, which therefore also applies to maps which are not solutions. For instance, let $X := \{0, \, 1, \, 2, \, \ast\}$, $a := (0 \, 1)$, $b := (1 \, 2) \in \Sym{X}$, and $q \colon X \to \bZ_2$, $q (\ast) := 1$, $q (0) = q(1) = q(2) := 0$. Put $l_x := a^{q (x)}$ and $r_x := b^{q (x)}$, for all $x \in X$. Since $q a = q b = q$, the map $R$ is non-degenerate and satisfies \equref{B1} and \equref{B3}, and $\Psi (X) = \bigl\{ (\Id_X, \, \Id_X), \, (a, \, b) \bigr\}$ is a subgroup of $\Sym{X} \times \Sym{X}$; its retraction is the flip map on a set with two elements. However, $R$ is not a solution of the braid equation:
\[
R^{12} R^{23} R^{12} (\ast, \, 0, \, \ast) = (\ast, \, 2, \, \ast) \neq (\ast, \, 1, \, \ast) = R^{23} R^{12} R^{23} (\ast, \, 0, \, \ast).
\]
\end{remarks}

We now derive the consequences announced in the Introduction.

\begin{corollary}\colabel{irretractable}
Let $(X, \, R)$ be an irretractable non-degenerate solution of the braid equation. Then $(X, \, R)$ arises from a skew left brace if and only if $\Psi (X)$ is a subgroup of $\Sym{X} \times \Sym{X}$. In this case there exists exactly one skew left brace $B = (X, \, +, \, \circ)$ on the set $X$ such that $R_B = R$, namely
\[
x \circ y = \Psi^{-1} \bigl( \Psi (x) \Psi (y) \bigr), \qquad x + y = x \circ l_x^{-1} (y), \qquad x, \, y \in X.
\]
\end{corollary}

\begin{proof}
If $R = R_B$ for a skew left brace $B = (X, \, +, \, \circ)$, then $\Psi \colon (X, \, \circ) \to \Sym{X} \times \Sym{X}$ is an injective morphism of groups, by \prref{socle}. Hence $\Psi (X)$ is a subgroup, $x \circ y = \Psi^{-1} \bigl( \Psi (x) \Psi (y) \bigr)$, and $x + y = x \circ l_x^{-1} (y)$ by \leref{identities}(1); in particular, $B$ is uniquely determined by $R$.

Conversely, assume that $\Psi (X)$ is a subgroup. Since $\Psi$ is injective, the projection $\pi \colon X \to \ol{X}$ is a bijection with $(\pi \times \pi) R = \ol{R} (\pi \times \pi)$, and $\ol{R} = R_Q$ by \thref{retraction}(2). Thus $(X, \, R)$ arises from a skew left brace.
\end{proof}

In general, the existence of a skew left brace with solution $R$ is a lifting problem through the projection $\pi \colon X \to \ol{X}$.

\begin{proposition}\prlabel{lifting}
Let $R$ be a non-degenerate map satisfying \equref{B1} and \equref{B3} such that $\Psi (X)$ is a subgroup of $\Sym{X} \times \Sym{X}$, and let $Q = (\ol{X}, \, +, \, \circ)$ be the skew left brace of \thref{retraction}. A group structure $(X, \, +)$ on $X$ is $R$-compatible if and only if it satisfies \equref{C1}, \equref{C3} and the projection $\pi \colon (X, \, +) \to (\ol{X}, \, +)$ is a morphism of groups.
\end{proposition}

\begin{proof}
Let $(X, \, +) \in \Comp (R)$. Then \equref{C1} and \equref{C3} hold by definition, $B_+$ is a skew left brace on $X$ with $R_{B_+} = R$, and $\pi \colon B_+ \to Q$ is a morphism of skew left braces, by \thref{retraction}(3). Conversely, assume that \equref{C1} and \equref{C3} hold and that $\pi$ is a morphism of groups. For $x$, $y \in X$ we have, by \leref{identities}(1) applied to $Q$,
\[
\pi \bigl( x + l_x (y) \bigr) = \pi (x) + \ol{l}_{\pi (x)} \bigl( \pi (y) \bigr) = \pi (x) \circ \pi (y),
\]
i.e. $[x + l_x (y)] = [x] \circ [y]$. By \thref{retraction}(1), $l_{x + l_x (y)} = l_x l_y$, which is \equref{C2}.
\end{proof}

Thus, a solution $(X, \, R)$ arises from a skew left brace if and only if $\Psi (X)$ is a subgroup and the additive group of $Q (X, \, R)$ can be lifted to a group structure on $X$ satisfying \equref{C1} and \equref{C3}. The next subsection shows that the second condition is of a different nature from the first.

\subsection{Necessary conditions which are not sufficient}\selabel{visible}

By \coref{irretractable}, for irretractable solutions the existence of a compatible group structure is equivalent to the condition that $\Psi (X)$ is a subgroup of $\Sym{X} \times \Sym{X}$. For arbitrary solutions this is no longer true: for instance, for the sub-solution $Y$ of \prref{notclosed} below, $\Psi (Y)$ is a subgroup of order $2$ of $\Sym{Y} \times \Sym{Y}$, but $Y$ does not arise from a skew left brace. More precisely, the class of solutions arising from skew left braces is closed neither under sub-solutions nor under quotients (\prref{notclosed}), and the necessary conditions {\rm (N1)}--{\rm (N4)} below, which can be tested on the map $R$, are not sufficient (\thref{family}).

Let $(X, \, R)$ be a solution. A \emph{sub-solution} is a subset $Y \subseteq X$ such that $R(Y \times Y) \subseteq Y \times Y$, together with the restriction of $R$. A \emph{congruence} of $(X, \, R)$ is an equivalence relation $\equiv$ on $X$ such that $x \equiv x'$ and $y \equiv y'$ imply $l_x (y) \equiv l_{x'} (y')$ and $r_y (x) \equiv r_{y'} (x')$; the map induced by $R$ on $X/\!\equiv$ is the corresponding \emph{quotient solution}. Sub-solutions and quotient solutions are again solutions of the braid equation.

The class of solutions arising from skew left braces is closed under finite direct products, since $R_{B \times B'} = R_B \times R_{B'}$, and under $R \mapsto R^{-1}$, since $R_B^{-1} = R_{B^{\rm op}}$, where $B^{\rm op} := (X, \, +^{\rm op}, \, \circ)$, $x +^{\rm op} y := y + x$, is the opposite skew left brace \cite[Theorem 4.1]{KT}. However, it is closed neither under sub-solutions nor under quotients:

\begin{proposition}\prlabel{notclosed}
Let $B := (\bZ_4, \, +, \, \circ)$ be the brace with $x \circ y := x + (-1)^x y$, whose solution is
\[
R_B (x, \, y) = \bigl( (-1)^x y, \, (-1)^y x \bigr), \qquad x, \, y \in \bZ_4 .
\]
Then $Y := \{1, \, 2, \, 3\}$ is a sub-solution of $(\bZ_4, \, R_B)$, the equivalence relation with classes $\{0, \, 2\}$, $\{1\}$, $\{3\}$ is a congruence of $(\bZ_4, \, R_B)$, and neither the sub-solution $Y$ nor the corresponding quotient solution arises from a skew left brace.
\end{proposition}

\begin{proof}
Since $1 + 2x = (-1)^x$ in $\bZ_4$, $B$ is the brace $B_1$ of \prref{psquare} for $p = 2$, with $l_x (y) = (-1)^x y$. As $l_x (y)$ and $y$ have the same parity, $l_{l_x (y)} = l_y$, and \equref{C3} gives $r_y (x) = l_y^{-1} (x) = (-1)^y x$.

The set $Y$ is invariant under $y \mapsto - y$, hence under all the maps $l_x$ and $r_y$; so it is a sub-solution. The maps $l_x = r_x$ depend only on the parity of $x$, which is constant on the classes $\{0, \, 2\}$, $\{1\}$, $\{3\}$, and $y \mapsto - y$ maps classes onto classes; so this equivalence relation is a congruence. Both $Y$ and the quotient have three elements, and neither of the two solutions is the flip map: $l_1 (1) = 3$ in $Y$, and $\ol{l}_{\{1\}}$ interchanges the classes $\{1\}$ and $\{3\}$. By \coref{prime}, they do not arise from skew left braces.
\end{proof}

As pointed out in \cite[Section 3]{ACM2}, the category ${\rm SLB}$ and the category $\mathcal{BR}$ of all solutions of the braid equation are (isomorphic to) varieties of algebras in the sense of universal algebra: a solution $(X, \, R)$ is viewed as the algebra $(X, \, \cdot, \, \ast)$ with $x \cdot y := l_x (y)$ and $x \ast y := r_y (x)$, and sub-solutions and quotient solutions are precisely the subalgebras and the quotient algebras. We obtain:

\begin{corollary}\colabel{nonvar}
The essential image $\mathcal{E}$ of the functor $\mathcal{S} \colon {\rm SLB} \to \mathcal{BR}$, $\mathcal{S} (B) = (B, \, R_B)$, i.e. the class of all solutions arising from skew left braces, is not a variety of algebras.

Moreover, $\mathcal{E}$, viewed as a full subcategory of $\mathcal{BR}$, is not even equivalent to a variety of algebras.
\end{corollary}

\begin{proof}
A variety of algebras is closed under subalgebras and quotient algebras; hence the first statement follows from \prref{notclosed}.

For the second one, recall that an idempotent endomorphism $h = h h$ of an object $A$ of a category \emph{splits} if there exist an object $A'$ and morphisms $p \colon A \to A'$, $i \colon A' \to A$ such that $h = i p$ and $p i = \Id_{A'}$. This property is preserved by equivalences of categories, and in a variety of algebras every idempotent endomorphism $h$ of an algebra $A$ splits: take $A' := h (A)$, which is a subalgebra, $p$ the corestriction of $h$ and $i$ the inclusion. Let $B$ be the brace of \prref{notclosed} and $h \colon \bZ_4 \to \bZ_4$, $h(0) := 2$ and $h(x) := x$ for $x \in \{1, \, 2, \, 3\}$. Then $h h = h$, and $h$ preserves parity and satisfies $h (- x) = - h (x)$, for all $x \in \bZ_4$; by the formula for $R_B$ given in \prref{notclosed}, $h$ is an endomorphism of the object $(\bZ_4, \, R_B)$ of $\mathcal{E}$. Assume that $h = i p$, where $p \colon (\bZ_4, \, R_B) \to (Z, \, R')$ and $i \colon (Z, \, R') \to (\bZ_4, \, R_B)$ are morphisms in $\mathcal{E}$ with $p i = \Id_Z$. Then $p$ is surjective, $i$ is injective and $i (Z) = i p (\bZ_4) = h (\bZ_4) = Y$. Hence $i$ is an isomorphism of solutions from $(Z, \, R')$ onto the sub-solution $Y$ of \prref{notclosed}, and $Y$ arises from a skew left brace, since $(Z, \, R')$ does. This contradicts \prref{notclosed}. Thus $h$ does not split in $\mathcal{E}$, and $\mathcal{E}$ is not equivalent to a variety of algebras.
\end{proof}

We now collect the properties of the solutions $R_B$ which can be read off the map $R$. An element $e \in X$ is a \emph{unit} of a map $R$ if $R(x, \, e) = (e, \, x)$ and $R(e, \, y) = (y, \, e)$, for all $x$, $y \in X$, i.e. if
\begin{equation}\eqlabel{unit}
l_e = r_e = \Id_X \qquad \text{and} \qquad l_x (e) = e = r_y (e), \quad \text{for all} \,\, x, \, y \in X.
\end{equation}
We denote by $U (R)$ the set of all units of $R$. Recall that $\Lambda (R) = \{ l_x \mid x \in X \}$, that $\Fix (S)$ denotes the set of common fixed points of a set $S$ of maps $X \to X$, and that $\Psi \colon X \to \Sym{X} \times \Sym{X}$ is the map \equref{Psi}.

\begin{proposition}\prlabel{nec}
Let $B = (X, \, +, \, \circ)$ be a skew left brace and $R = R_B$. Then:
\begin{enumerate}[(1)]
\item $\Psi (X)$ is a subgroup of $\Sym{X} \times \Sym{X}$, and for every $g \in \Psi (X)$ the fibre $\Psi^{-1} (g)$ has the cardinality of $\Soc (B)$;
\item the derived rack of $R$ is the conjugation rack of the group $(X, \, +)$;
\item $\Fix (S)$ is a subgroup of $(X, \, +)$, for every subset $S \subseteq \Lambda (R)$;
\item $U (R) = \Soc (B) \cap \Fix \bigl( \Lambda (R) \bigr)$ is a subgroup of $(X, \, +)$, and for every $x \in X$ the set $\Fix \bigl( \Lambda (R) \bigr) \cap \bigl( x + \Soc (B) \bigr)$ is either empty or a coset $v + U(R)$, for some $v \in X$.
\end{enumerate}
\end{proposition}

\begin{proof}
(1) follows from \prref{socle}, (2) is \rerefs{recognition}(1), and (3) holds since $\Lambda (R) \subseteq \Aut (X, \, +)$.

(4) If $e \in U(R)$, then $l_e = r_e = \Id_X$, hence $e \in \Soc (B)$ by \prref{socle}, and $e \in \Fix \bigl( \Lambda (R) \bigr)$ by \equref{unit}. Conversely, let $u \in \Soc (B) \cap \Fix \bigl( \Lambda (R) \bigr)$. Then $l_u = r_u = \Id_X$ by \prref{socle}, $l_x (u) = u$ for all $x \in X$, and \equref{C3} gives, $u$ being central in $(X, \, +)$,
\[
r_y (u) = l_{l_u (y)}^{-1} \bigl( - l_u (y) + u + l_u (y) \bigr) = l_y^{-1} (u) = u.
\]
Hence $u \in U(R)$. Being the intersection of two subgroups, $U(R)$ is a subgroup of $(X, \, +)$.

Finally, put $F := \Fix \bigl( \Lambda (R) \bigr)$ and $S := \Soc (B)$, let $x \in X$ and assume that $v \in F \cap (x + S)$. Then $x + S = v + S$, since $S$ is a normal subgroup of $(X, \, +)$, and $F$ is a subgroup of $(X, \, +)$ by (3). Hence, for $w \in v + S$, we have $w \in F$ if and only if $- v + w \in F \cap S = U(R)$, i.e. $F \cap (x + S) = v + U(R)$.
\end{proof}

The properties in \prref{nec}, in the form {\rm (N1)}--{\rm (N4)} below, make no reference to the skew left brace $B$ and are invariant under isomorphisms of solutions. Hence, by Lagrange's theorem, every solution $(X, \, R)$ on a finite set which arises from a skew left brace satisfies the following necessary conditions, which can be tested on the map $R$:
\begin{enumerate}
\item[(N1)] $\Psi (X)$ is a subgroup of $\Sym{X} \times \Sym{X}$ and all the non-empty fibres of $\Psi$ have the same cardinality;
\item[(N2)] the derived operation of $R$ is the conjugation rack of some group structure on $X$;
\item[(N3)] $|\Fix (S)|$ divides $|X|$, for every subset $S \subseteq \Lambda (R)$;
\item[(N4)] $U(R) \neq \emptyset$, $|U(R)|$ divides the cardinality of every non-empty fibre of $\Psi$, and every such fibre meets $\Fix \bigl( \Lambda (R) \bigr)$ in either $0$ or $|U(R)|$ elements.
\end{enumerate}
We have not included in (N4) the transitivity of the action of ${\rm Aut} \, (X, \, R)$ on $U(R)$, since it holds for every non-degenerate map $R$: all the maps $l_x$ and $r_y$ fix $U(R)$ pointwise, hence leave $X \setminus U(R)$ invariant, and therefore, by \equref{unit} and \equref{morcomp}, every permutation of $U(R)$, extended by the identity of $X \setminus U(R)$, is an automorphism of $(X, \, R)$.

Unfortunately, the necessary conditions (N1)--(N4) are not sufficient: \thref{family} provides an infinite family of counterexamples. We first need the following elementary lemma.

\begin{lemma}\lelabel{index2}
Let $(G, \, +)$ be an abelian group, $H$ a subgroup of index $2$ of $G$ and $\alpha \in \Aut (G, \, +)$ such that $\alpha (h) = h$, for all $h \in H$. Then $\alpha^2 = \Id_G$.
\end{lemma}

\begin{proof}
Let $g \in G \setminus H$. Since $\alpha (H) = H$, we have $\alpha (g) \notin H$, i.e. $\alpha (g) = g + h$ for some $h \in H$. As $2g \in H$, we get $2g = \alpha (2g) = 2g + 2h$, hence $2h = 0$ and $\alpha^2 (g) = g + 2h = g$. Thus $\alpha^2$ is the identity on $H \cup \{g\}$, which generates $G$, and therefore $\alpha^2 = \Id_G$.
\end{proof}

\begin{theorem}\thlabel{family}
Let $m$ be a positive integer, $A$ a set with $m$ elements and $X := \bZ_4 \times \{0, \, 1\} \times A$. Let $a \in \Sym{X}$ and $\nu \colon X \to \bZ_4$ be given by
\[
a (t, \, \varepsilon, \, \alpha) := (t + \varepsilon, \, \varepsilon, \, \alpha), \qquad \nu (t, \, \varepsilon, \, \alpha) := 2t + \varepsilon,
\]
and let $l_x := a^{\nu (x)}$, for all $x \in X$. Then
\[
R \colon X \times X \to X \times X, \qquad R (x, \, y) := \bigl( l_x (y), \, l_y (x) \bigr),
\]
is an involutive non-degenerate solution of the braid equation on a set with $8m$ elements, which satisfies the conditions {\rm (N1)}--{\rm (N4)} and does not arise from a skew left brace.
\end{theorem}

\begin{proof}
Let $\omega \colon X \to \{0, \, 1\}$, $\omega (t, \, \varepsilon, \, \alpha) := \varepsilon$, and $X_\varepsilon := \omega^{-1} (\varepsilon)$. The permutation $a$ has order $4$: it fixes all the elements of $X_0$, and each of its powers $a^k$, $k \in \{1, \, 2, \, 3\}$, has no fixed points in $X_1$. Hence the maps $l_x$ are well defined, and $R$ is non-degenerate. Note that $\nu (x) \equiv \omega (x) \pmod 2$, so that $2 \nu (x) = 2 \omega (x)$ in $\bZ_4$, and that
\begin{equation}\eqlabel{nuformula}
\nu \bigl( l_x (y) \bigr) = \nu (y) - 2 \, \omega (y) \, \nu (x) = \nu (y) - 2 \, \omega (x) \, \omega (y), \qquad \text{for all} \,\, x, \, y \in X.
\end{equation}
We prove \equref{nuformula}. The second equality holds since $2 \nu (x) = 2 \omega (x)$. For the first one, if $\omega (y) = 0$, then $y$ is fixed by $a$, hence $l_x (y) = y$, and both sides are equal to $\nu (y)$. If $\omega (y) = 1$, say $y = (t, \, 1, \, \alpha)$, then $l_x (y) = a^{\nu (x)} (y) = \bigl( t + \nu (x), \, 1, \, \alpha \bigr)$, so
\[
\nu \bigl( l_x (y) \bigr) = 2t + 2 \nu (x) + 1 = \nu (y) + 2 \nu (x) = \nu (y) - 2 \nu (x),
\]
since $4 \nu (x) = 0$ in $\bZ_4$; this is the first equality, as $\omega (y) = 1$.

We now prove that $R$ is an involutive solution. By \equref{nuformula},
\begin{equation}\eqlabel{expo}
l_{l_x (y)} \, l_y = a^{2 \nu (y) - 2 \omega (x) \omega (y)} = a^{2 \omega (y) (1 - \omega (x))} \quad \text{and} \quad l_{l_x (y)} \, l_{l_y (x)} = a^{\nu (x) + \nu (y) - 4 \omega (x) \omega (y)} = l_x l_y .
\end{equation}
The first formula shows that $l_{l_x (y)} \, l_y (x) = x$, for all $x$, $y \in X$: if $\omega (x) = 1$ the exponent is zero, and if $\omega (x) = 0$ then $x$ is fixed by $a$. Hence
\[
R^2 (x, \, y) = R \bigl( l_x (y), \, l_y (x) \bigr) = \Bigl( l_{l_x (y)} \, l_y (x), \,\, l_{l_y (x)} \, l_x (y) \Bigr) = (x, \, y).
\]
Since $r_y = l_y$, the second formula of \equref{expo} is \equref{B1}. By \leref{derived}(2), $R$ is a solution of the braid equation.

We now show that $R$ satisfies the conditions {\rm (N1)}--{\rm (N4)}. We have $\Psi (x) = \bigl( a^{\nu (x)}, \, a^{- \nu (x)} \bigr)$, and each fibre of $\nu$ has $2m$ elements. Thus $\Psi (X) = \{ (a^k, \, a^{-k}) \mid k \in \bZ_4 \}$ is a cyclic group of order $4$ and all the non-empty fibres of $\Psi$ have $2m$ elements, which is (N1). The derived operation of $R$ is $x \dl y = x$, by \leref{derived}(1), and this is the conjugation rack of any abelian group structure on $X$; so (N2) holds. For $S \subseteq \Lambda (R) = \{ \Id_X, \, a, \, a^2, \, a^3 \}$, the set $\Fix (S)$ is either $X$ or $X_0$, and $|X_0| = 4m$ divides $8m$; this is (N3). Finally, by \equref{unit}, $e \in U(R)$ if and only if $\nu (e) = 0$ and $a (e) = e$, hence $U(R) = \{0, \, 2\} \times \{0\} \times A$ has $2m$ elements. The fibres of $\Psi$ on which $\nu$ is even are contained in $X_0 = \Fix \bigl( \Lambda (R) \bigr)$, while those on which $\nu$ is odd are contained in $X_1$, which does not meet $X_0$. Hence every non-empty fibre of $\Psi$ has $2m = |U(R)|$ elements and meets $\Fix \bigl( \Lambda (R) \bigr)$ in either $0$ or $|U(R)|$ elements, which is (N4).

Finally, we show that $R$ does not arise from a skew left brace. Assume that $(X, \, +) \in \Comp (R)$. By \prref{involutive}(1), $(X, \, +)$ is abelian. By \equref{C1}, $a = l_{(0, 1, \alpha)}$ is an automorphism of $(X, \, +)$, and its set of fixed points $X_0$ is a subgroup with $4m$ elements, i.e. of index $2$. By \leref{index2}, $a^2 = \Id_X$, a contradiction. By \thref{recognition}, $(X, \, R)$ does not arise from a skew left brace.
\end{proof}

\section{An explicit full embedding of \texorpdfstring{${\rm SLB}$}{SLB} into \texorpdfstring{$\mathcal{BR}$}{BR}}\selabel{embedding}

The standard functor $\mathcal{S} \colon {\rm SLB} \to \mathcal{BR}$, $\mathcal{S} (B) := (B, \, R_B)$ of \equref{functorSa}, used throughout the literature on skew left braces, is neither full nor injective on isomorphism classes of objects. Indeed, if $(B, \, +)$ is an abelian group and $x \circ y := x + y$, then $R_B = \tau_B$ is the flip map; hence every map between two such skew left braces is a morphism of the corresponding solutions, and two non-isomorphic abelian groups on the same set give the same solution. Nor is $\mathcal{S}$ essentially surjective, as shown by the counterexamples given so far, which complement the one in \cite[Proposition 3.2]{ACM2}. From a categorical point of view, this is not entirely satisfactory.

In this section we construct an explicit full embedding of ${\rm SLB}$ into $\mathcal{BR}$. In fact, the construction works for the category ${\rm BiMag}$ of all bi-magmas $(B, \, +, \, \circ)$, whose morphisms are the maps preserving both operations $+, \circ \colon B\times B \to B$ \cite[Section 1]{ACM2}; ${\rm SLB}$ is a full subcategory of ${\rm BiMag}$, since a map between two groups which preserves the multiplications is a morphism of groups.

\begin{lemma}\lelabel{sigmasol}
Let $X$ be a set, $(\sigma_y)_{y \in X}$ a family of maps $\sigma_y \colon X \to X$ and $R \colon X \times X \to X \times X$, $R (x, \, y) := \bigl( \sigma_y (x), \, y \bigr)$. Then $R$ is a solution of the
braid equation if and only if
\begin{equation}\eqlabel{sigmaid}
\sigma_y \sigma_y = \sigma_y \qquad {\rm and} \qquad \sigma_{\sigma_z (y)} \sigma_y = \sigma_{\sigma_z (y)},
\end{equation}
for all $y$, $z \in X$. In this case $R^2 = R$. Moreover, if $(X', \, R')$, $R' (x', \, y') = \bigl( \sigma'_{y'} (x'), \, y' \bigr)$, is another solution of this form, then a map $f \colon X \to X'$ is a morphism of solutions if and only if $f \sigma_y = \sigma'_{f (y)} f$, for all $y \in X$.
\end{lemma}

\begin{proof}
For all $x$, $y$, $z \in X$ we have
\begin{align*}
R^{12} R^{23} R^{12} (x, \, y, \, z) &= R^{12} R^{23} \bigl( \sigma_y (x), \, y, \, z \bigr) = R^{12} \bigl( \sigma_y (x), \, \sigma_z (y), \, z \bigr) = \bigl( \sigma_{\sigma_z (y)} (\sigma_y (x)), \, \sigma_z (y), \, z \bigr),\\
R^{23} R^{12} R^{23} (x, \, y, \, z) &= R^{23} R^{12} \bigl( x, \, \sigma_z (y), \, z \bigr) = R^{23} \bigl( \sigma_{\sigma_z (y)} (x), \, \sigma_z (y), \, z \bigr) = \bigl( \sigma_{\sigma_z (y)} (x), \, \sigma_z (\sigma_z (y)), \, z \bigr),
\end{align*}
so $R$ is a solution if and only if \equref{sigmaid} holds. The first identity of \equref{sigmaid} gives $R^2 = R$. Finally, $(f \times f) R = R' (f \times f)$ means $\bigl( f (\sigma_y (x)), \, f (y) \bigr) = \bigl( \sigma'_{f (y)} (f (x)), \, f (y) \bigr)$, for all $x$, $y \in X$.
\end{proof}

The idea of the construction is the following: the two operations of a bi-magma $B$ are encoded by four maps from a copy $P_B$ of $B \times B$ to $B$, namely the two projections and the two operations themselves, and nine auxiliary elements are added in order to ensure that every morphism of the corresponding solutions preserves each of these four maps.

Let now $(B, \, +, \, \circ)$ be a bi-magma, let $P_B := \{ \langle x, \, y \rangle \mid x, \, y \in B \}$ be a copy of $B \times B$, and let $U := \{u_1, \, u_2, \, u_3, \, u_4, \, u_5\}$ and $E := \{p_1, \, p_2, \, s, \, m\}$ be two sets of new symbols. Put
\[
X_B := B \sqcup P_B \sqcup U \sqcup E, \qquad N_B := B \sqcup P_B \sqcup U,
\]
and let $\kappa \colon N_B \to U$ and $d \colon E \to U$ be given by
\[
\kappa (u_1) = u_2, \quad \kappa (u_2) = u_1, \quad \kappa (u_3) = u_1, \quad \kappa (u_4) = u_3, \quad \kappa (u_5) = u_4, \quad \kappa (b) = u_3, \quad \kappa (\langle x, \, y \rangle) = u_4,
\]
\[
d (p_1) = u_1, \qquad d (p_2) = u_3, \qquad d (s) = u_4, \qquad d (m) = u_5,
\]
for all $b$, $x$, $y \in B$. For any $y \in X_B$ we define the maps $\sigma_y \colon X_B \to X_B$ as follows:
\begin{itemize}
\item for $y \in N_B$, $\sigma_y$ is the constant map with value $\kappa (y)$;
\item for $e \in E$, $\sigma_e$ fixes every element of $U \sqcup B$ and every element of $E \setminus \{e\}$, $\sigma_e (e) := d (e)$, and
\[
\sigma_{p_1} (\langle x, \, y \rangle) := x, \qquad \sigma_{p_2} (\langle x, \, y \rangle) := y, \qquad \sigma_s (\langle x, \, y \rangle) := x + y, \qquad \sigma_m (\langle x, \, y \rangle) := x \circ y.
\]
\end{itemize}

Finally, for all $x$, $y \in X_B$ we define:

\begin{equation}\eqlabel{solfunctor}
\mathcal{R}_B \colon X_B \times X_B \to X_B \times X_B, \qquad \mathcal{R}_B (x, \, y) := \bigl( \sigma_y (x), \, y \bigr).
\end{equation}

\begin{lemma}\lelabel{XBsol}
For any bi-magma $(B, \, +, \, \circ)$, $(X_B, \, \mathcal{R}_B)$ is an idempotent solution of the braid equation.
\end{lemma}

\begin{proof}
It is enough to check \equref{sigmaid}. If $y \in N_B$, then $\sigma_y$ is constant, hence idempotent. For $e \in E$, the map $\sigma_e$ fixes every element of $U \sqcup B$, maps $P_B$ into $B$, maps $e$ into $U$ and fixes the other elements of $E$; hence $\sigma_e \sigma_e = \sigma_e$.

For the second identity of \equref{sigmaid}, let $y$, $z \in X_B$ and $w := \sigma_z (y)$. If $w \in N_B$, then $\sigma_w$ is constant and $\sigma_w \sigma_y = \sigma_w$. If $w \in E$, then $z \notin N_B$, since otherwise $w = \kappa (z) \in U$; thus $z \in E$, and since $\sigma_z$ maps $N_B \sqcup \{z\}$ into $N_B$, we get $y \in E \setminus \{z\}$ and $w = y$. Hence $\sigma_w \sigma_y = \sigma_y \sigma_y = \sigma_y = \sigma_w$. We conclude by \leref{sigmasol}.
\end{proof}

For a morphism of bi-magmas $g \colon B \to B'$ let $\widehat{g} \colon X_B \to X_{B'}$ be the map which is the identity on $U \sqcup E$ and is given by $\widehat{g} (b) = g (b)$ and $\widehat{g} (\langle x, \, y \rangle) = \langle g (x), \, g (y) \rangle$, for all $b$, $x$, $y \in B$. As before, we use the same symbols $u_i$, $p_1$, $p_2$, $s$, $m$ in $X_B$ and in $X_{B'}$, and we denote by $\sigma'_c$, $c \in X_{B'}$, and $\kappa'$ the corresponding maps of $X_{B'}$.

Recall that a functor $F \colon \mathcal{C} \to \mathcal{D}$ is a \emph{full embedding} if it is injective on objects and, for all objects $C$, $C'$ of $\mathcal{C}$, the map ${\rm Hom}_{\mathcal{C}} (C, \, C') \to {\rm Hom}_{\mathcal{D}} \bigl( F(C), \, F(C') \bigr)$, $f \mapsto F(f)$, is bijective, i.e. $F$ is full and faithful \cite{Ago}. In this case, the corestriction of $F$ is an isomorphism between $\mathcal{C}$ and the full subcategory of $\mathcal{D}$ whose objects are the $F(C)$, $C \in \mathcal{C}$: its inverse maps $F(C)$ to $C$ and $F(f)$ to $f$.

If, instead, we consider the essential image of $F$, i.e. the full subcategory of $\mathcal{D}$ whose objects are all the objects isomorphic to some $F(C)$, then $F$ induces an equivalence between $\mathcal{C}$ and its essential image, since its corestriction is full, faithful and essentially surjective \cite[Theorem 3.8.5]{Ago}.

\begin{theorem}\thlabel{SLBembed}
The assignment $(B, \, +, \, \circ) \mapsto (X_B, \, \mathcal{R}_B)$, $g \mapsto \widehat{g}$, is a full embedding of ${\rm BiMag}$ into the category $\mathcal{BR}$ of all solutions of the braid equation.

In particular, its restriction to ${\rm SLB}$ is a full embedding of the category of skew left braces into $\mathcal{BR}$.
\end{theorem}

\begin{proof}
By \leref{sigmasol}, a map $f \colon X_B \to X_{B'}$ is a morphism of solutions if and only if $f \sigma_y = \sigma'_{f (y)} f$, for all $y \in X_B$. First, $\widehat{g}$ satisfies this condition. If $y \in N_B$, then $\widehat{g} (y) \in N_{B'}$ and both sides are the constant map with value $\kappa (y)$, since $\widehat{g}$ preserves the three summands $B$, $P_B$, $U$ and is the identity on $U$. If $y = e \in E$, both sides coincide on $U \sqcup B \sqcup E$ by definition, and on $P_B$ because $g$ preserves $+$ and $\circ$: for instance, $\widehat{g} (\sigma_s (\langle x, \, y \rangle)) = g (x + y) = g (x) + g (y) = \sigma'_s (\langle g (x), \, g (y) \rangle)$.

Since, moreover, $\widehat{\Id_B} = \Id_{X_B}$ and $\widehat{g' g} = \widehat{g'} \, \widehat{g}$, we have proved that the assignment $(B, \, +, \, \circ) \mapsto (X_B, \, \mathcal{R}_B)$, $g \mapsto \widehat{g}$, is a functor ${\rm BiMag} \to \mathcal{BR}$. This functor is faithful, since $g = \widehat{g}|_B$, and injective on objects, since the bi-magma $B$ can be recovered from $(X_B, \, \mathcal{R}_B)$: $B = \sigma_{p_1} (P_B)$, $x + y = \sigma_s (\langle x, \, y \rangle)$ and $x \circ y = \sigma_m (\langle x, \, y \rangle)$.

It remains to prove that the functor is full. Let $f \colon (X_B, \, \mathcal{R}_B) \to (X_{B'}, \, \mathcal{R}_{B'})$ be a morphism of solutions. We shall use the following facts, which follow directly from the definitions. For $c \in X_{B'}$, the map $\sigma'_c$ is constant if and only if $c \in N_{B'}$, and then its value is $\kappa' (c)$. For $e \in E$, the map $\sigma'_e$ fixes $U$ pointwise and $\sigma'_e (e) = d (e)$. The map $d$ is injective, with image $D := \{u_1, \, u_3, \, u_4, \, u_5\}$, and the only fixed points of $\kappa'^2$ are $u_1$ and $u_2$. Finally, if $y \in N_B$, then $f (\kappa (y)) = f (\sigma_y (x)) = \sigma'_{f (y)} (f (x))$, for all $x \in X_B$; hence

\begin{equation}\eqlabel{kappaf}
\kappa' (f (y)) = f (\kappa (y)), \qquad \text{whenever } y \in N_B \ \text{and} \ f (y) \in N_{B'}.
\end{equation}

We shall prove in five steps that $f = \widehat{g}$ for a morphism of bi-magmas $g \colon B \to B'$, namely $g := f|_B$. The idea is that the elements of $U \sqcup E$ form a rigid frame, which every morphism of solutions fixes pointwise (Steps 1--3). This forces $f$ to map $B$ into $B'$ and $P_B$ into $P_{B'}$ (Step 4); then $f$ is determined by its restriction to $B$, which preserves $+$ and $\circ$ (Step 5).

Step 1: $\{f (u_1), \, f (u_2)\} = \{u_1, \, u_2\}$. Put $c := f (u_1)$ and $c' := f (u_2)$. Since $\sigma_{u_1}$ and $\sigma_{u_2}$ are the constant maps with values $u_2$ and $u_1$, we get $\sigma'_c (c) = c'$ and $\sigma'_{c'} (c') = c$. If $c \in E$, then $c' = \sigma'_c (c) = d (c) \in D \subseteq N_{B'}$, so $c = \sigma'_{c'} (c') = \kappa' (c') \in U$, a contradiction; hence $c \in N_{B'}$ and, in the same way, $c' \in N_{B'}$. Thus $c' = \kappa' (c)$ and $c = \kappa' (c') = \kappa'^2 (c)$, so that $c \in \{u_1, \, u_2\}$ and $c' = \kappa' (c)$ is the other element of $\{u_1, \, u_2\}$.

Step 2: $f (E) \subseteq E$. For $e \in E$, the map $\sigma_e$ fixes $u_1$ and $u_2$, hence $\sigma'_{f (e)}$ fixes the two distinct elements $f (u_1)$ and $f (u_2)$. Thus $\sigma'_{f (e)}$ is not constant, i.e. $f (e) \in E$.

Step 3: $f$ is the identity on $U \sqcup E$. By Step 2, $f (d (e)) = f (\sigma_e (e)) = \sigma'_{f (e)} (f (e)) = d (f (e)) \in D$, for all $e \in E$. For $e = p_1$ we get $f (u_1) \in D \cap \{u_1, \, u_2\} = \{u_1\}$; hence $f (u_1) = u_1$, $f (u_2) = u_2$ and, $d$ being injective, $f (p_1) = p_1$. Next, by \equref{kappaf}, $\kappa' (f (u_3)) = f (u_1) = u_1$, and $u_3$ is the only element of $D$ whose image under $\kappa'$ is $u_1$; hence $f (u_3) = u_3$ and $f (p_2) = p_2$. In the same way, $\kappa' (f (u_4)) = f (u_3) = u_3$ gives $f (u_4) = u_4$ and $f (s) = s$, and $\kappa' (f (u_5)) = f (u_4) = u_4$ gives $f (u_5) = u_5$ and $f (m) = m$.

Step 4: $f (B) \subseteq B'$ and $f (P_B) \subseteq P_{B'}$. Let $b \in B$. Since $\sigma_b (u_1) = u_3$, we get $\sigma'_{f (b)} (u_1) = u_3$. On the other hand, $\sigma'_e (u_1) = u_1$ for $e \in E$, while $\sigma'_c (u_1) = \kappa' (c)$ for $c \in N_{B'}$; hence $f (b) \in \kappa'^{-1} (u_3) = \{u_4\} \sqcup B'$. In the same way, $\sigma_{\langle x, \, y \rangle} (u_1) = u_4$ gives $f (\langle x, \, y \rangle) \in \kappa'^{-1} (u_4) = \{u_5\} \sqcup P_{B'}$. Now $b = \sigma_{p_1} (\langle b, \, b \rangle)$, so $f (b) = \sigma'_{p_1} (f (\langle b, \, b \rangle)) \in \{u_5\} \sqcup B'$, and therefore $f (b) \in B'$. Finally, for $x$, $y \in B$ we have $f (x) = \sigma'_{p_1} (f (\langle x, \, y \rangle))$; if $f (\langle x, \, y \rangle) = u_5$, this would give $f (x) = u_5 \notin B'$. Hence $f (\langle x, \, y \rangle) \in P_{B'}$.

Step 5: $f = \widehat{g}$, where $g := f|_B$ is a morphism of bi-magmas. By Step 4, $g := f|_B \colon B \to B'$ is well defined. For $x$, $y \in B$, write $f (\langle x, \, y \rangle) = \langle x', \, y' \rangle$; then $x' = \sigma'_{p_1} (f (\langle x, \, y \rangle)) = f (\sigma_{p_1} (\langle x, \, y \rangle)) = g (x)$ and, in the same way, $y' = g (y)$. Thus $f (\langle x, \, y \rangle) = \langle g (x), \, g (y) \rangle$ and
\[
g (x + y) = f (\sigma_s (\langle x, \, y \rangle)) = \sigma'_s (\langle g (x), \, g (y) \rangle) = g (x) + g (y), \qquad g (x \circ y) = f (\sigma_m (\langle x, \, y \rangle)) = g (x) \circ g (y).
\]
Hence $g$ is a morphism of bi-magmas and, by Step 3, $f = \widehat{g}$. The last statement holds since ${\rm SLB}$ is a full subcategory of ${\rm BiMag}$.
\end{proof}

\begin{corollary}\colabel{SLBsub}
The category ${\rm SLB}$ of skew left braces is isomorphic to a full subcategory of the category of idempotent solutions of the braid equation.

${\rm SLB}$ is not equivalent to the essential image $\mathcal{E}$ of the standard functor $\mathcal{S} \colon {\rm SLB} \to \mathcal{BR}$ given by \equref{functorSa}.
\end{corollary}

\begin{proof}
By \thref{SLBembed} and \leref{XBsol}, the functor $B \mapsto (X_B, \, \mathcal{R}_B)$ is a full embedding of ${\rm SLB}$ into $\mathcal{BR}$ whose image consists of idempotent solutions. As recalled before \thref{SLBembed}, a full embedding induces an isomorphism between its domain and the full subcategory of its codomain whose objects are the images of the objects of the domain.

The second statement follows from \coref{nonvar}, since ${\rm SLB}$ is a variety of algebras; we also give a direct argument. Note that the one-element skew left brace is an initial object of ${\rm SLB}$. On the other hand, $\mathcal{E}$ has no initial object. Indeed, let $(X, \, R)$ be an object of $\mathcal{E}$; then $X \neq \emptyset$, since the underlying set of a skew left brace is non-empty. The flip map $\tau$ of $\bZ_2$ is the solution of the trivial brace $(\bZ_2, \, +, \, +)$, so $(\bZ_2, \, \tau)$ is an object of $\mathcal{E}$. For $k \in \bZ_2$, the constant map $c_k \colon X \to \bZ_2$, $c_k (x) := k$, is a morphism of solutions $(X, \, R) \to (\bZ_2, \, \tau)$, since both $(c_k \times c_k) R$ and $\tau (c_k \times c_k)$ are the constant map with value $(k, \, k)$. Thus there are two distinct morphisms $(X, \, R) \to (\bZ_2, \, \tau)$, and $(X, \, R)$ is not an initial object of $\mathcal{E}$. Since equivalences of categories preserve initial objects, ${\rm SLB}$ and $\mathcal{E}$ are not equivalent.
\end{proof}

Recall that a category is \emph{algebraic} if it admits a full embedding into the category of all algebras of a given type, and \emph{alg-universal} if every algebraic category admits a full embedding
into it \cite[Chapter I, 8.4 and 8.6]{PultrTrnkova80}. Since a composition of full embeddings is a full embedding, if $\mathcal{A}$ is an alg-universal category and $F \colon \mathcal{A} \to \mathcal{C}$ is a full embedding, then $\mathcal{C}$ is alg-universal: for every algebraic category $\mathcal{K}$ and every full embedding $G \colon \mathcal{K} \to \mathcal{A}$, the composition $F G \colon \mathcal{K} \to \mathcal{C}$ is a full embedding.

\begin{corollary}\colabel{alguniv}
The category $\mathcal{BR}$ of all solutions of the braid equation and the category $\mathcal{YB}$ of all solutions of the Yang--Baxter equation are alg-universal. Moreover, the full subcategory of $\mathcal{BR}$ consisting of the idempotent solutions of the form $R (x, \, y) = \bigl( \sigma_y (x), \, y \bigr)$ is alg-universal.
\end{corollary}

\begin{proof}
The category of all magmas $(B, \, \cdot)$ is alg-universal \cite[Chapter II, 5.4]{PultrTrnkova80}, and $(B, \, \cdot) \mapsto (B, \, \cdot, \, \cdot)$ is a full embedding of it into ${\rm BiMag}$: a map between two bi-magmas of this form preserves both operations if and only if it preserves the operation $\cdot$. Composing it with the full embedding of \thref{SLBembed}, we obtain a full embedding of the category of magmas into $\mathcal{BR}$, whose values are idempotent solutions of the form \equref{solfunctor}; since these solutions form a full subcategory of $\mathcal{BR}$, it is also a full embedding into this subcategory. By the above remark, both $\mathcal{BR}$ and this subcategory are alg-universal. Finally, $\mathcal{YB}$ is alg-universal, being isomorphic to $\mathcal{BR}$ via $(X, \, R) \mapsto (X, \, \tau_X R)$.
\end{proof}

\section{Concluding remarks and open questions}\selabel{conclusion}

We have characterized the essential image of the functor $\mathcal{S} \colon {\rm SLB} \to \mathcal{BR}$, $\mathcal{S}(B) := (B, \, R_B)$, given by \equref{functorSa}. 
How large is this image? As \prref{asymptotic} shows, up to isomorphism, the proportion of non-degenerate solutions on a set with $n$ elements arising from skew left braces tends to zero as 
$n \to \infty$, even if we restrict ourselves to involutive solutions.

Our results leave several questions open, some of which we list below.

\emph{Question 1.} Determine the number of isomorphism classes of solutions arising from skew left braces on a set with $p^n$ elements, for an arbitrary prime $p$; the cases $n = 1$ and $n = 2$ are settled by \coref{prime} and \prref{psquare}.

\emph{Question 2.} For which natural classes of solutions are the conditions {\rm (N1)}--{\rm (N4)} sufficient?

\emph{Question 3.} Does ${\rm SLB}$ admit a full embedding into the category of bijective or of involutive solutions?

\subsection*{Acknowledgements}
The author warmly thanks A. Saki for promptly sharing his preprint \cite{Saki}, which addresses Question 1 above. The author used Claude Opus~5.5 (Anthropic) and ChatGPT 6.2 Astra (OpenAI) as assistants during the preparation of this paper: for literature search, to assist in working out and checking constructions and proofs, for the computations behind Tables~\ref{tab:count} and~\ref{tab:bij}, for proofreading and improving the English. The questions studied and the main results were formulated by the author, who verified all statements, proofs and computations and takes sole responsibility for them.



\newcommand{\Addresses}{{%
  \bigskip
  \footnotesize
  \textsc{University of Bucharest, Faculty of Mathematics and Computer Science}
  \par\nopagebreak
  \textsc{Str. Academiei 14, RO-010014 Bucharest 1, Romania}
  \par\nopagebreak
  \textit{E-mail address}: \texttt{gigel.militaru@gmail.com}
}}

\Addresses

\end{document}